%% file: main.tex
\documentclass[11pt,reqno]{amsart}

\usepackage[T1]{fontenc}
\usepackage{amsmath,amssymb,mathtools}
\usepackage{mathrsfs}
\usepackage{graphicx}
\usepackage{hyperref}
\usepackage[nameinlink,noabbrev,capitalise]{cleveref}
\hypersetup{
  colorlinks=true,
  linkcolor=blue,
  citecolor=blue,
  urlcolor=blue
}

\theoremstyle{plain}
\newtheorem{theorem}{Theorem}[section]
\newtheorem{lemma}[theorem]{Lemma}
\newtheorem{proposition}[theorem]{Proposition}

\theoremstyle{definition}
\newtheorem{definition}[theorem]{Definition}

\theoremstyle{remark}
\newtheorem{remark}[theorem]{Remark}

\AddToHook{env/lemma/begin}{\crefalias{theorem}{lemma}}
\AddToHook{env/proposition/begin}{\crefalias{theorem}{proposition}}
\AddToHook{env/corollary/begin}{\crefalias{theorem}{corollary}}
\AddToHook{env/definition/begin}{\crefalias{theorem}{definition}}
\AddToHook{env/example/begin}{\crefalias{theorem}{example}}
\AddToHook{env/remark/begin}{\crefalias{theorem}{remark}}

\newcommand{\Z}{\mathbb{Z}}
\newcommand{\Q}{\mathbb{Q}}

\numberwithin{equation}{section}

\author{Hua Li}
\address{Mathematical Research Center, Shandong University, Jinan, Shandong 250100, China}
\email{huali@mail.sdu.edu.cn}


\begin{document}

\title{An \texorpdfstring{$\ell$}{ell}-adic approach to Ramanujan's partition congruences I}
\dedicatory{Dedicated to Professor H.~H.~Chan on the occasion of his 60th birthday}
\begin{abstract}
In this article, we develop an approach to Ramanujan's partition
congruences modulo powers of $5$ using $\ell$-adic modular forms. We apply this approach to prove the congruences modulo every power of $5$. The cases of powers of $7$ and $11$ will be treated in a subsequent article.
\end{abstract}
\maketitle

\input{sections/section1_introduction.tex}

\input{sections/section2_U_l.tex}
\input{sections/section3_serre.tex}

\input{sections/section4_p5.tex}
\input{sections/section5_sharpness.tex}
\input{sections/section6_summary.tex}
\section*{Acknowledgements}
The author thanks Professor Heng Huat Chan for introducing
him to the study of Ramanujan's partition congruences and for his patient
guidance in studying Serre's theory of $\ell$-adic modular forms.
The idea for this paper grew out of the proof of an assertion of Ramanujan developed in correspondence between Chan and Serre \cite[Theorems~5.15.2 and~5.15.3, pp.~155--157]{AndrewsBerndt2012}.
The author is also grateful to Professor Chan for his
encouragement and his suggestions on the exposition and typesetting.

\section*{Conflict of interest}
The author declares that there is no conflict of interest.
\bibliographystyle{plain}
\bibliography{references}
\end{document}

%% file: sections/section1_introduction.tex
\section{Introduction}
Let $p(n)$ denote the number of unrestricted partitions of an integer $n$,
with 
\begin{equation*}
  p(0)=1 \quad\text{and}\quad p(n)=0 \text{ for } n<0.
\end{equation*}
In 1919, S.~Ramanujan \cite{Ramanujan1919Partitions} recorded
the congruences
\begin{align}
    p(5n+4)&\equiv0\pmod5,\label{mod5}\\
    p(7n+5)&\equiv0\pmod7\label{mod7} \\ \intertext{and}
    p(11n+6)&\equiv0\pmod{11}\label{mod11}
\end{align}
for every integer $n\ge0$.
He proved the first two congruences in the same paper.
A proof of the congruence modulo $11$ appeared in
\cite[(4.7)]{Ramanujan1921Partitions}.

Ramanujan also conjectured extensions of these congruences
to powers of $5$, $7$, and $11$ in \cite{Ramanujan1919Partitions}. S.~Chowla \cite{Chowla1934Partitions} showed that Ramanujan's conjecture
fails modulo $7^3$ for $p(243)$, since $24\cdot243\equiv1\pmod{7^3}$
whereas $p(243)\not\equiv0\pmod{7^3}$. In 1938, G.~N.~Watson \cite{Watson1938Partitions} proved the
congruences for all powers of $5$ and the corrected
congruences for powers of $7$.

For a prime $\ell\ge5$ and
an integer $t\ge1$, let $\beta_\ell(t)$ be the unique
integer satisfying
\[
    0\le\beta_\ell(t)<\ell^t
    \quad\text{and}\quad
    24\beta_\ell(t)\equiv1\pmod{\ell^t}.
\]
The Ramanujan partition congruences modulo powers of
$5$, $7$, and $11$ are
\begin{align}
    p(5^tn+\beta_5(t))
    &\equiv0\pmod{5^t},\label{eq:RC5}\\
    p(7^tn+\beta_7(t))
    &\equiv0\pmod{7^{\lfloor t/2\rfloor+1}}\label{eq:RC7}\\
\intertext{and}
    p(11^tn+\beta_{11}(t))
    &\equiv0\pmod{11^t}\label{eq:RC11}
\end{align}
for every integer $n\ge0$ and every integer $t\ge1$.
A.~O.~L.~Atkin \cite{Atkin1967Ramanujan} proved the congruences
for all powers of $11$ in 1967. The proofs of Watson and Atkin used modular equations. For a proof of the congruences for all powers of $5$ that avoids modular equations, see M.~D.~Hirschhorn and D.~C.~Hunt \cite{HirschhornHunt1981}. For a modern interpretation of Ramanujan's partition congruences
in terms of overconvergent modular forms, see F.~Calegari's lecture
notes \cite[Sections~4.6--4.7]{Calegari2013Congruences}.

In this article, we prove \eqref{eq:RC5} using $\ell$-adic modular
forms. Our approach can be adapted to prove \eqref{eq:RC7} and
\eqref{eq:RC11}. It can also be used to discover and prove new
congruences. We will discuss these congruences in subsequent articles.

We introduce the notation used throughout this paper.

For a prime $\ell$, let $\Q_\ell$ denote the field of $\ell$-adic
numbers, obtained by completing $\Q$ with respect to the absolute value
$|x|_\ell=\ell^{-v_\ell(x)}$, where $v_\ell$ is the $\ell$-adic valuation normalized by
$v_\ell(\ell)=1$. Its ring of integers is
\[
 \Z_\ell=\{x\in\Q_\ell:v_\ell(x)\ge0\},
\]
with the convention $v_\ell(0)=+\infty$.
Given a formal power series 
\begin{equation*}
    F(q)=\sum_{n=0}^{\infty}a_nq^n\in\Q_\ell[[q]],
\end{equation*}
define
\begin{equation}\label{UVtheta}
 U_\ell F=\sum_{n=0}^{\infty}a_{\ell n}q^n,
 \qquad V_\ell F=\sum_{n=0}^{\infty}a_nq^{\ell n}\quad \text{and}
 \quad\theta F=q\frac{dF}{dq}=\sum_{n=1}^{\infty}na_nq^n.   
\end{equation}
It follows directly from \eqref{UVtheta} that
\begin{equation}\label{eq:Utheta}
 U_\ell V_\ell=1,\qquad
 U_\ell\theta=\ell\theta U_\ell,\qquad
 \theta V_\ell=\ell V_\ell\theta.
\end{equation}
The identity $U_\ell\theta=\ell\theta U_\ell$ in
\eqref{eq:Utheta} is the starting point of this paper. The factor $\ell$ in this identity motivates us to transfer
our study from $U_\ell$ to $\theta$.

Let
\begin{equation*}
    \Delta=\Delta(q)=q\prod_{n=1}^{\infty}(1-q^n)^{24},
    \qquad q=e^{2\pi i\tau},\quad \operatorname{Im}\tau>0.
\end{equation*}
The function $\Delta$ is the unique normalized cusp form of weight $12$
on $\operatorname{SL}_2(\Z)$.
We first express the Ramanujan partition congruences
\eqref{eq:RC5} as divisibility conditions
on the Fourier coefficients obtained by repeatedly applying
$U_5$ to suitable powers of $\Delta$.

Using J.-P.~Serre's theory of $\ell$-adic modular forms, we pass from $U_5$
to $\theta$ and show that the Ramanujan congruences \eqref{eq:RC5} are equivalent
to the solvability of
\begin{equation*}
    \mathcal{L}H_{5,j}\equiv 1\pmod{5^{j}}
\end{equation*}
in $\mathcal{M}_{-2}(\Z_{5})$ for every $j\ge 1$, where $\mathcal L$
is the operator defined in \eqref{sec2:L}.
The space $\mathcal{M}_{-2}(\Z_{5})$ is defined after \Cref{sec2:weight-exists}. 
The description of $\mathcal{M}_{-2}(\Z_{5})$ in \cref{propsec2:coordinates}
allows us to work with polynomial representatives modulo each power of $5$.
We carry out the construction of polynomial solutions in this paper.

Let $E_4(q)$ and $E_6(q)$ be the normalized Eisenstein series of weights $4$
and $6$, respectively, on $\operatorname{SL}_2(\Z)$. Following Ramanujan's
notation, we write
\begin{equation*}
    \begin{aligned}
        P(q)&=E_2(q)=1-24\sum_{k=1}^{\infty}\frac{kq^k}{1-q^k},\\
        Q(q)&=E_4(q)=1+240\sum_{k=1}^{\infty}\frac{k^3q^k}{1-q^k},\\
        R(q)&=E_6(q)=1-504\sum_{k=1}^{\infty}\frac{k^5q^k}{1-q^k}.
    \end{aligned}
\end{equation*}
Set
\begin{equation*}
    E(q)=\prod_{n=1}^{\infty}(1-q^n),\qquad
    z(q)=\frac{\Delta(q)}{Q^{3}(q)},\qquad
    f_5(q)=\frac{R(q)}{Q^{2}(q)}.
\end{equation*}
Expanding each factor of $E^{-1}(q)$ as a geometric series gives
Euler's partition generating function
\cite[Theorem~1.1, Eq.~(1.2.3)]{Andrews1976Partitions}
\begin{equation}\label{eq:partition-generating-function}
    E^{-1}(q)=\sum_{n=0}^{\infty}p(n)q^n.
\end{equation}
By \Cref{lem:Q-hypergeometric}, the hypergeometric series
\begin{equation*}
 C(z)=\sum_{n=0}^{\infty}\frac{(6n)!}{(3n)!(n!)^3}z^n
\end{equation*}
satisfies
\begin{equation*}
 C^{2}(z(q))=Q(q).
\end{equation*}
Define the coefficients $g^{-}_n$ by
\begin{equation*}
 g^{-}(z)=C^{-5/4}(z)
        =\sum_{n=0}^{\infty}g^{-}_nz^n,
\end{equation*}
where all fractional powers here and below are defined by formal
binomial expansions with constant term $1$.
Let
\begin{equation*}
 b_0=1,\qquad
 b_n=1728^n\prod_{r=1}^{n}\frac{24r-13}{24r-1}
 \quad(n\ge1).
\end{equation*}
Let
\begin{equation*}
 s_n=
 \begin{cases}
  1, & \text{if } n=0,\\[4pt]
  \displaystyle b_n\left(1+\sum_{k=1}^{n}
              \frac{g^{-}_k}{(1-24k)b_k}\right), & \text{if } n\ge1.
 \end{cases}
\end{equation*}
Set 
\[
S(z)=\sum_{n=0}^{\infty}s_nz^n.
\]
As a byproduct of our construction, we obtain the identity
(see \Cref{thm:fcs})
\begin{align}
 E(q)\sum_{k=0}^{\infty}\frac{p(k)}{1-24k}q^k
 &=f_5(q)C^{5/4}(z(q))S(z(q))\notag\\
 &=\frac{R(q)}{Q^{11/8}(q)}
   S\left(\frac{\Delta(q)}{Q^{3}(q)}\right)
   \in\Z_5[[q]].\label{intro:p5-identity}
\end{align}
Elementary $5$-adic estimates show that $S(z)\in\Z_5[[z]]$
and establish the $5$-integrality of the right-hand side of
\eqref{intro:p5-identity}. Since $E^{-1}(q)\in\Z_5[[q]]$, we deduce that
\[
 \frac{p(k)}{1-24k}\in\Z_5,\qquad \text{for all } k\ge0.
\]
Taking $k=5^tn+\beta_5(t)$ in this $5$-integrality statement
gives \eqref{eq:RC5}.

Throughout the paper, a congruence between two formal
power series is understood coefficientwise.

\subsection*{Methodology and AI Declaration}
The overall mathematical framework of this article was conceived and
developed by the author. Specifically, the author independently
established the reduction of Ramanujan's partition congruences
\eqref{eq:RC5} to $U_5$-divisibility conditions in
\Cref{sec:coefficient-extraction}, the transfer to $\theta$-preimage congruences and the differential congruences $\mathcal{L}H_{5,j}\equiv 1\pmod{5^j}$ in $\mathcal{M}_{-2}(\Z_5)$
using Serre's theory of $\ell$-adic modular forms together with the
coordinate description of $\mathcal{M}_{-2}(\Z_5)$ in
\Cref{sec2:serre}, the formal change of variable from $q$ to $z$ in
\Cref{p5:section}, and the $5$-adic valuation estimates for the
coefficients of $C(z)$ (\Cref{cn}).

During the technical simplification of the transformed differential
operator in \Cref{p5:section}, the author used ChatGPT (GPT-6.1 Sol).
In particular, after the change of variable from $q$ to $z$ introduced
the formal power series $P(q(z))f_{5}(q(z))$, ChatGPT (GPT-6.1 Sol)
suggested using the classical hypergeometric identity $C^2(z(q))=Q(q)$
(\Cref{lem:Q-hypergeometric}) to eliminate this term, and suggested
approximating the resulting logarithmic derivative of $C(z)$ using
Dwork congruences (\Cref{sec3:Dwork}). ChatGPT (GPT-6.1 Sol) also
suggested several references, namely
\cite{AndrewsAskeyRoy1999,Bosch2014,Chudnovsky1989,HuberSchultzYe2023,KanekoZagier1998,MellitVlasenko2016,Zagier2008},
and was consulted for pre-submission checks of mathematical accuracy
and references.

No computer algebra software or formal proof verification software was
used in obtaining or verifying the results of this article, and no
external code or research data were generated. All mathematical
arguments, computations, proofs, and references were independently
checked, verified, and written in full by the author, who takes full
responsibility for the accuracy, originality, and content of this
article.

%% file: sections/section2_U_l.tex
\section{Coefficient extraction}\label{sec:coefficient-extraction}
We use the following elementary lifting lemma
(see \cite[Chapter~II, \S4]{Serre1979LocalFields}).
\begin{lemma}\label{lemma:lift}
Let $A$ be a commutative ring, let $X,Y\in A[[q]]$, and let $\ell$ be
a prime. If $X\equiv Y\pmod{\ell^i A[[q]]}$ for some integer $i\ge1$, then
\[
 X^\ell\equiv Y^\ell\pmod{\ell^{i+1}A[[q]]}.
\]
\end{lemma}
\begin{proof}
Write $X=Y+\ell^i Z$ with $Z\in A[[q]]$. Then
\[
X^{\ell}=Y^{\ell}+\sum_{j=1}^{\ell}\binom{\ell}{j}Y^{\ell-j}(\ell^i Z)^j
\equiv Y^{\ell}\pmod{\ell^{i+1}A[[q]]}.\qedhere
\]
\end{proof}
From \Cref{lemma:lift}, we deduce by induction that, for every integer $m\ge1$ and every prime $\ell$,
\[
  E^{\ell^m}(q)\equiv
 E^{\ell^{m-1}}(q^\ell)\pmod{\ell^m}.
\]
This observation enables us to handle the family of congruences \eqref{eq:RC5}
uniformly. 

For integers $d\ge0$,
$e\ge1$ and a prime $\ell$, define
\begin{equation}\label{Jde}
\mathcal J_{d,e}=\{F\in\Z_{\ell}[[q]]:
      U_\ell^{d+s}F\in\ell^s\Z_{\ell}[[q]]\ (1\le s\le e)\}.    
\end{equation}
Let $F=\sum\limits_{n=0}^{\infty} a_nq^n\in \Z_{\ell}[[q]]$.
If $F\in \mathcal{J}_{d,e}$, then
\begin{equation}\label{vln}
 v_\ell(a_0)\ge e,\qquad
 v_\ell(a_n)\ge\min\{e,\max\{v_\ell(n)-d,0\}\}\quad(n>0).
\end{equation}
Conversely, if \eqref{vln} holds, then $F\in\mathcal J_{d,e}$.

\begin{lemma}\label{intro:unit-invariance}
Fix integers $d\ge0$ and $e\ge1$, a prime $\ell$, and a formal power series $F\in\Z_\ell[[q]]$.
Suppose that 
\begin{equation*}
 B\in\Z_{\ell}[[q]]^{\times}\quad\text{and}\quad
\theta B\in\ell^m\Z_{\ell}[[q]],   
\end{equation*}
where $m\ge d+e$ is an integer. Then
\[
 F\in\mathcal J_{d,e}\quad\text{if and only if}\quad
 BF\in\mathcal J_{d,e}.
\]
\end{lemma}
\begin{proof}
Let 
\begin{gather*}
F=\sum_{n=0}^{\infty} a_n q^n \\ \intertext{and} B=\sum_{i=0}^{\infty} b_i q^i,
\end{gather*} 
 where $a_n,b_i\in\Z_\ell$ for all $n,i\ge0$.
Suppose $F\in\mathcal{J}_{d,e}$, so that the coefficients $a_n$ satisfy \eqref{vln}.
Since 
\[
\theta B=\sum_{i=1}^{\infty} i b_i q^i\in\ell^m\Z_\ell[[q]],
\]
 we have $v_\ell(i)+v_\ell(b_i)=v_\ell(i b_i)\ge m$ for every $i>0$.
Combined with $v_\ell(b_i)\ge0$, this yields
\begin{equation}\label{thetaB}
 v_\ell(b_i)\ge\max\{0,m-v_\ell(i)\}\qquad(i>0).
\end{equation}

Write
\begin{equation*}
 BF=\sum_{N=0}^{\infty} c_N q^N\in\Z_\ell[[q]],\qquad
 c_N=\sum_{i=0}^{N} b_i a_{N-i}.
\end{equation*}
By \eqref{Jde}, to prove $BF\in\mathcal{J}_{d,e}$, we fix an integer $s$ with $1\le s\le e$ and show that $v_\ell(c_N)\ge s$ for every integer $N\ge0$ with $v_\ell(N)\ge d+s$.

Suppose $N=0$. Since $b_0\in\Z_\ell$ and $v_\ell(a_0)\ge e$ by \eqref{vln}, we have
\begin{equation*}
 v_\ell(c_0)=v_\ell(b_0 a_0)=v_\ell(b_0)+v_\ell(a_0)\ge e\ge s.
\end{equation*}
Now fix $N>0$ with $v_\ell(N)\ge d+s$. By the ultrametric inequality,
\[
v_\ell(c_N)\ge\min_{0\le i\le N} v_\ell(b_i a_{N-i}),
\]
so it suffices to show that
$v_\ell(b_i a_{N-i})\ge s$ for every integer $0\le i\le N$.
We distinguish three cases.

\emph{Case 1:} Suppose $v_\ell(i)\ge d+s$ (which includes $i=0$, as $v_\ell(0)=+\infty$).
If $i=N$, then by \eqref{vln}, $v_\ell(a_{N-i})=v_\ell(a_0)\ge e\ge s$.
If $i<N$, then 
\[
v_\ell(N-i)\ge\min\{v_\ell(N),v_\ell(i)\}\ge d+s,
\]
so $v_\ell(N-i)-d\ge s$. By \eqref{vln},
\begin{equation*}
 v_\ell(a_{N-i})\ge\min\{e,\max\{v_\ell(N-i)-d,0\}\}\ge\min\{e,s\}=s.
\end{equation*}
Since $v_\ell(b_i)\ge0$, both subcases give 
\[
v_\ell(b_i a_{N-i})=v_\ell(b_i)+v_\ell(a_{N-i})\ge s.
\]

\emph{Case 2:} Next, suppose $d\le v_\ell(i)<d+s$.
Since $v_\ell(N)\ge d+s$, the ultrametric inequality yields $v_\ell(N-i)=v_\ell(i)$.
Because $0\le v_\ell(i)-d<s\le e$, \eqref{vln} gives
\begin{equation*}
 v_\ell(a_{N-i})\ge\min\{e,\max\{v_\ell(i)-d,0\}\}=v_\ell(i)-d.
\end{equation*}
Since $i>0$, \eqref{thetaB} gives $v_\ell(b_i)\ge m-v_\ell(i)$.
We obtain
\begin{align*}
 v_\ell(b_i a_{N-i})&=v_\ell(b_i)+v_\ell(a_{N-i})\\
 &\ge(m-v_\ell(i))+(v_\ell(i)-d)\\
 &=m-d\ge e\ge s.
\end{align*}

\emph{Case 3:} Finally, suppose $0\le v_\ell(i)<d$.
By \eqref{thetaB}, we have
\begin{equation*}
 v_\ell(b_i)\ge m-v_\ell(i)>m-d\ge e\ge s.
\end{equation*}
This implies $v_\ell(b_i a_{N-i})=v_\ell(b_i)+v_\ell(a_{N-i})\ge v_\ell(b_i)>e\ge s$.

Combining all three cases, we obtain $v_\ell(c_N)\ge s$ for every $N\ge0$ with $v_\ell(N)\ge d+s$.
Hence
\[
U_\ell^{d+s}(BF)\in\ell^s\Z_\ell[[q]]\qquad \text{for all } 1\le s\le e,
\]
which implies that $BF\in\mathcal{J}_{d,e}$.

For the converse, suppose $BF\in\mathcal{J}_{d,e}$.
Since $B\in\Z_\ell[[q]]^\times$, we have 
\[
B^{-1}\in\Z_\ell[[q]]^\times.
\]
Then
\begin{equation*}
 \theta(B^{-1})=-B^{-2}\theta B\in\ell^m\Z_\ell[[q]].
\end{equation*}
Applying the forward implication with $B^{-1}$ and $BF$ in place of $B$ and $F$, we conclude that $F=B^{-1}(BF)\in\mathcal{J}_{d,e}$.
\end{proof}

For an integer $h\ge1$ and a prime $\ell\ge5$, define
\begin{equation}\label{rlh*}
 r_{\ell,h}^*=\frac{\ell^{2h}-1}{24}.
\end{equation}
Note that $r_{\ell,h}^*$ is an integer since $\ell^2\equiv1\pmod{24}$.
\begin{proposition}\label{intro:block}
Let $\ell\ge5$ be a prime, $d\ge0$, $e\ge1$ and $h\ge 1$ be integers with $d+e\le2h$. Let $r_{\ell,h}^*$ be defined by \eqref{rlh*}. Then
\begin{equation}\label{Uldss}
   U_\ell^{d+s}\Delta^{r_{\ell,h}^*}
                 \in\ell^s\Z_\ell[[q]]
                   \quad (1\le s\le e)  
\end{equation}
if and only if
\begin{equation}\label{pldss}
    p(\ell^{d+s}n+\beta_\ell(d+s))\equiv0\pmod{\ell^s}\quad
                    (n\ge0,\ 1\le s\le e).
\end{equation}
\end{proposition}
\begin{proof}
Put $r=r_{\ell,h}^*$. Condition \eqref{Uldss} says that
\begin{equation*}
    \Delta^{r}\in \mathcal{J}_{d,e}.
\end{equation*}
By \eqref{eq:partition-generating-function}, we have
\[
 \Delta^r=q^{r}E^{\ell^{2h}-1}(q)=E^{\ell^{2h}}(q)
             q^r\sum_{n=0}^{\infty}p(n)q^n.
\]
Now
\begin{gather*}
E^{\ell^{2h}}(q)\in \Z_{\ell}[[q]]^{\times}\\
\intertext{and}
\theta\bigl(E^{\ell^{2h}}(q)\bigr)=\ell^{2h}E^{\ell^{2h}-1}(q)(\theta E(q))\in \ell^{2h}\Z_{\ell}[[q]].
\end{gather*}
\cref{intro:unit-invariance} shows that $\Delta^{r}\in\mathcal{J}_{d,e}$ if and only if 
\[
q^{r}\sum_{n=0}^{\infty}p(n)q^n\in\mathcal{J}_{d,e}.
\]
For $1\le t\le2h$, one has
$r+\beta_\ell(t)\equiv0\pmod{\ell^t}$ and
\begin{equation*}
 U_\ell^t\left(q^r\sum_{n=0}^{\infty}p(n)q^n\right)
 =q^{(r+\beta_\ell(t))/\ell^t}
       \sum_{n=0}^{\infty}p(\ell^t n+\beta_\ell(t))q^n.
\end{equation*}
Taking $t=d+s\le d+e\le 2h$, for every $1\le s \le e$, we deduce that \eqref{Uldss} is equivalent to \eqref{pldss}.
\end{proof}

\begin{theorem}\label{thm:U511}
For a fixed integer $k\ge1$, write
\begin{equation*}
 h_k=\left\lceil\frac k2\right\rceil,
 \qquad r_{5,k}=\frac{5^{2h_k}-1}{24}.
\end{equation*}
Then
\begin{equation*}
 U_5^s\Delta^{r_{5,k}}
       \in5^s\Z_5[[q]]\qquad(1\le s\le k)
\end{equation*}
if and only if
\begin{equation*}
 p(5^t n+\beta_5(t))\equiv0\pmod{5^t}
 \qquad(n\ge0,\ 1\le t\le k).
\end{equation*}
\end{theorem}
\begin{proof}
Since $k\le2h_k$, we may apply \cref{intro:block} with
$\ell=5$, $d=0$, $e=k$, and $h=h_k$.
\end{proof}

%% file: sections/section3_serre.tex
\section{Serre's theory of \texorpdfstring{$\ell$}{ell}-adic modular forms}\label{sec2:serre}
Throughout this section, $\ell\ge5$ is a prime. We recall the
definitions and the results of Serre that will be used below.

\subsection{Modular forms mod \texorpdfstring{$\ell$}{ell}}
Let $M_k(\Q)$ denote the space of modular forms
of weight $k$ on $\operatorname{SL}_2(\Z)$ with rational
Fourier coefficients. The subspace of $M_k(\Q)$ with zero
constant coefficient is denoted by $S_k$. For an even integer $k\ge2$,
write
\[
 E_k=1-\frac{2k}{B_k}\sum_{n=1}^{\infty}\sigma_{k-1}(n)q^n,
 \qquad \sigma_j(n)=\sum_{d\mid n}d^j,
\]
where $B_k$ is the $k$th Bernoulli number.
We will use the following identities \cite[Eqs.~(30), (42), and (44)]{Ramanujan1916Arithmetical}.
\begin{subequations}\label{sec2:Ramanujan-identities}
\begin{gather}
 1728\Delta=Q^3-R^2,\label{eq:Delta-QR}\\
 \theta\Delta=P\Delta,\label{eq:theta-Delta}\\
 \theta P=\frac{P^2-Q}{12},\label{eq:theta-P}\\
 \theta Q=\frac{PQ-R}{3},\label{eq:theta-Q}\\
 \theta R=\frac{PR-Q^2}{2}.\label{eq:theta-R}
\end{gather}
\end{subequations}

For $f\in M_k(\Q)\cap\Z_\ell[[q]]$, let $\widetilde f\in\mathbb F_\ell[[q]]$
be its reduction modulo $\ell$. Let $\widetilde M_k$ be the space of all
such reductions, and put
\begin{equation*}
\widetilde M=\sum_{k\in\Z}\widetilde M_k.    
\end{equation*}
By the von Staudt--Clausen theorem \cite[Chapter~X, Theorem~2.1]{Lang1976ModularForms}, we have 
\begin{equation*}
E_{\ell-1}\equiv1\pmod\ell.  
\end{equation*}
Let $A_\ell(X,Y)$ be
the isobaric polynomial such that $E_{\ell-1}=A_\ell(Q,R)$. Then
\begin{equation*}
 \widetilde M\simeq
 \mathbb F_\ell[X,Y]/(\widetilde A_\ell(X,Y)-1).
\end{equation*}
For $\alpha \in \Z/(\ell-1)\Z$, define
\begin{equation*}
    \widetilde{M}^{\alpha} := \bigcup_{k\equiv\alpha\,(\mathrm{mod}\,\ell-1)} \widetilde{M}_{k}.
\end{equation*}
Then
\begin{equation*}
        \widetilde{M} = \bigoplus_{\alpha \in \Z/(\ell-1)\Z} \widetilde{M}^{\alpha}.
    \end{equation*}
These are the structure theorems of H.~P.~F.~Swinnerton-Dyer \cite{SwinnertonDyer1973Ladic}, \cite[\S1.2]{Serre1973}.

\begin{definition}\label{sec2:filtration-definition}
For a nonzero $g\in\widetilde M_k$ for some $k$, define its filtration by
\[
 w_\ell(g)=\min\{k\ge0:g\in\widetilde M_k\}.
\]
Set $w_\ell(0)=-\infty$.
\end{definition}

\begin{theorem}[{\cite[Lemmas 1 and 2 of \S2.2]{Serre1973}}]
\label{sec2:filtration-results}
If $0\ne f\in\widetilde M_k$, one has
\[
 \theta f\in\widetilde M_{k+\ell+1}\quad \text{and}
 \quad w_\ell(\theta f)\le w_\ell(f)+\ell+1,
\]
with equality if and only if $\ell\nmid w_\ell(f)$. In addition,
\begin{equation}\label{sec2:U-filtration}
 w_\ell(U_\ell f)
       \le\ell+\frac{w_\ell(f)-1}{\ell}.
\end{equation}
\end{theorem}

S.~Ahlgren and M.~Boylan \cite{AhlgrenBoylan2003} studied
the filtrations of the successive $\theta$-iterates of
$\Delta^{(\ell^2-1)/24}$, which form its $\theta$-cycle.
They showed that \eqref{mod5}--\eqref{mod11} are the only congruences
of the form $p(\ell n+\beta)\equiv0\pmod\ell$ for all integers $n\ge0$,
where $\ell\ge5$ is prime and $\beta$ is an integer with $0\le\beta<\ell$.

We now give a proof of \eqref{mod5}--\eqref{mod11} using
\Cref{sec2:filtration-results}.
Let $\ell\in\{5,7,11\}$, put $r=(\ell^2-1)/24$, and set
$g=\widetilde{U_\ell\Delta^r}$. Let $T_\ell$ be the Hecke operator on level-one modular forms of weight
$12r$ \cite[\S5.2]{DiamondShurman2005}. Its action on $q$-expansions
\cite[Proposition~5.2.2(a)]{DiamondShurman2005} is given by
\[
 T_\ell=U_\ell+\ell^{12r-1}V_\ell.
\]
Since $\Delta^r$ has integral coefficients, we have
$g=\widetilde{T_\ell\Delta^r}$. Thus $g$ is the reduction of a modular
form of weight $12r$. As $12r=(\ell-1)(\ell+1)/2$, we have
$g\in\widetilde{M}^{0}$.

Suppose that $g\ne0$. Applying \eqref{sec2:U-filtration} to
$f=\widetilde{\Delta^r}$ and using $w_\ell(f)\le12r$, we obtain
\[
 w_\ell(g)\le\ell+\frac{12r-1}{\ell}
 =\frac{3\ell^2-3}{2\ell}<2(\ell-1).
\]
Since $w_\ell(g)\equiv0\pmod{\ell-1}$, it follows that
$w_\ell(g)$ is either $0$ or $\ell-1$. The first possibility is
excluded because $g$ is nonzero and has zero constant coefficient.
Hence $w_\ell(g)=\ell-1$. But $S_4=S_6=S_{10}=0$, contradicting $g\ne0$. Therefore $U_\ell\Delta^r\equiv0\pmod{\ell}$.
Applying \cref{intro:block} with $h=1$, $d=0$, and $e=1$ gives
\eqref{mod5}--\eqref{mod11}.

\begin{remark}
On page~158 of his \emph{Lost Notebook}
\cite{Ramanujan1988LostNotebook}, Ramanujan claimed that for every prime
$\ell\ge5$,
\begin{equation}\label{eq:Ramanujan-lost-notebook}
    \Delta^{(\ell^2-1)/24}\equiv\theta J+F\pmod\ell
\end{equation}
for some modular forms $J$ and $F$ on $\operatorname{SL}_2(\Z)$ with integral
Fourier coefficients. He further asserted that $F$ has weight $\ell-1$.
Ramanujan's claim immediately implies \eqref{mod5}--\eqref{mod11}.
For the first proof of this assertion due to J.-P.~Serre in response to H.~H.~Chan's request for the proof of \eqref{eq:Ramanujan-lost-notebook}, see
\cite[pp.~155--157]{AndrewsBerndt2012}.
\end{remark}

\subsection{Serre's \texorpdfstring{$\ell$}{ell}-adic modular forms}
For a formal power series
\begin{equation*}
  F=\sum_{n=0}^{\infty} a_nq^n\in\Q_\ell[[q]],   
\end{equation*}
define
\begin{equation}\label{norm}
  v_\ell(F)=\inf_{n\ge0}v_\ell(a_n),\qquad
 \|F\|_\ell=\ell^{-v_\ell(F)}.   
\end{equation}
By convention, $v_{\ell}(0)$ is defined to be $+\infty$. The valuation $v_{\ell}(F)$ may be $-\infty$ for general $F\in\Q_{\ell}[[q]]$, but for an $\ell$-adic modular form as defined below, it is always bounded below (see \Cref{bounded}).

For $F,G\in\Q_\ell[[q]]$ and an integer $j\ge0$, we take both
\begin{equation*}
 F\equiv G\pmod{\ell^j}\qquad \text{and}\qquad v_\ell(F-G)\ge j    
\end{equation*}
as
\begin{equation*}
 F-G\in\ell^j\Z_\ell[[q]].    
\end{equation*}
The same convention applies to formal power series in
other variables and to Laurent formal power series.

Put
\[
  X_\ell=\varprojlim_{b\ge1}
      \Z/((\ell-1)\ell^{b-1})\Z
       \simeq\Z_\ell\times\Z/(\ell-1)\Z.
\]
Integers embed diagonally in $X_\ell$. A weight is called
even if it belongs to $2 X_\ell$.

\begin{definition}[{\cite[\S1.4(b)]{Serre1973}}]\label{sec2:Serre-definition}
An $\ell$-adic modular form is a formal power series $F\in\Q_\ell[[q]]$
for which there is a sequence of level-one modular forms $\{F_{i}\}_{i=0}^{\infty}, F_i\in M_{k_i}(\Q)$ such that
$v_\ell(F_i-F)\to+\infty$. We say $\lim_{i\to\infty} F_{i}=F$.
\end{definition}

\begin{theorem}[{\cite[Theorem~2]{Serre1973}}]
\label{sec2:weight-exists}
For a nonzero $\ell$-adic modular form $F$, choose 
a sequence of level-one modular forms $\{F_{i}\}_{i=0}^{\infty}, F_i\in M_{k_i}(\Q)$ such that $\lim_{i\to\infty}F_{i}=F$.
Then the weight sequence $\{k_{i}\}_{i=0}^{\infty}$ has a limit in $X_{\ell}$. Let
\begin{equation*}
k=\lim_{i\to\infty} k_i\in X_\ell.   
\end{equation*}
Then $k$ depends on $F$, but is independent of the choice of approximating sequence $\{F_{i}\}_{i=0}^{\infty}$.  The weight of $F$ is defined to be $k$. By convention, the zero form belongs to every even weight space.
\end{theorem}

We denote the space of $\ell$-adic modular forms of weight $k$ by
$\mathcal M_k(\Q_\ell)$ and its integral lattice by
\[
 \mathcal M_k(\Z_\ell)
       =\mathcal M_k(\Q_\ell)\cap\Z_\ell[[q]].
\]
In particular $M_{k}(\Q)\subseteq\mathcal{M}_{k}(\Q_{\ell}).$
\begin{remark}\label{bounded}
    Every level-one modular form with rational Fourier coefficients has bounded denominators \cite[\S3.1(d)]{Serre1973}, and the valuation $v_{\ell}(F)$ of any $\ell$-adic modular form $F$ is bounded below \cite[\S1.5]{Serre1973}, so $\|\cdot\|_{\ell}$ is a well-defined norm on $\mathcal{M}_{k}(\Q_{\ell})$. Moreover, $\mathcal{M}_{k}(\Q_{\ell})$ is a Banach space with respect to $\|\cdot\|_{\ell}$ \cite[\S1.4(c)]{Serre1973}.
\end{remark}
\begin{theorem}[{\cite[Theorem~1']{Serre1973}}]\label{sec2:weight-results}
If nonzero $\ell$-adic modular forms $F,G$ have weights
$k,k'$ and
\[
 v_\ell(F-G)\ge v_\ell(F)+b\qquad(b\ge1),
\]
then $k,k'$ have the same image in
$\Z/((\ell-1){\ell}^{b-1})\Z$.    
\end{theorem}

\begin{theorem}[{\cite[Theorems 4 and 5]{Serre1973}}]\label{sec2:operators}
For $k\in2 X_\ell$,
\[
 U_\ell,V_\ell:\mathcal M_k(\Q_\ell)
          \longrightarrow\mathcal M_k(\Q_\ell),\qquad
 \theta:\mathcal M_k(\Q_\ell)
          \longrightarrow\mathcal M_{k+2}(\Q_\ell).
\]
Furthermore, for any $h\in X_{\ell}$, the operator
\[
 \mathcal R_h\left(\sum_{n=0}^{\infty} a_nq^n\right)
       :=\sum_{\substack{n=1\\\ell\nmid n}}^{\infty}n^h a_nq^n
\]
sends $\mathcal M_k(\Q_\ell)$ into
$\mathcal M_{k+2h}(\Q_\ell)$.
\end{theorem}
For any prime $\ell$ and $h\in X_{\ell}$, we note that $U_{\ell}$, $V_{\ell}$, $\theta$ and $\mathcal{R}_{h}$ all preserve $\ell$-integrality. We have $P\in\mathcal M_2(\Z_\ell)$ as shown in the example immediately preceding \cite[Theorem 5]{Serre1973}. 

\subsection{Transferring from \texorpdfstring{$U_{\ell}$}{U ell}
to \texorpdfstring{$\theta$}{theta}}
By \cref{sec2:operators}, $\mathcal{R}_{-1}$ lowers the weight of a given $\ell$-adic modular form by $2$. Comparing coefficients gives
\begin{equation}\label{sec2:I-identities}
 \theta\mathcal{R}_{-1}=\mathcal{R}_{-1}\theta=1-V_\ell U_\ell.
\end{equation}

\begin{theorem}\label{sec2:theta-criterion}
Let $F\in\mathcal M_k(\Z_\ell)$ and let $a\ge1$ be an integer. The following conditions
are equivalent.
\begin{enumerate}
\item There exists $G_a\in\mathcal M_{k-2}(\Z_\ell)$ such that
      $\theta G_a\equiv F\pmod{\ell^a}$.
\item There exists $G\in\Z_\ell[[q]]$ such that
      $\theta G\equiv F\pmod{\ell^a}$.
\item $U_\ell^{i}F\in\ell^{i}\Z_\ell[[q]]$ for $1\le i\le a$.
\end{enumerate}
If these conditions hold, one may take
\begin{equation}\label{sec2:canonical-preimage}
 G_{a}=G_{a}(F):
   =\sum_{i=0}^{a-1}V_\ell^{i}\mathcal{R}_{-1}(\ell^{-i}U_\ell^{i}F).
\end{equation}
\end{theorem}
\begin{proof}
The first condition implies the second. If $F=\theta G+\ell^a C$
with $G,C$ $\ell$-integral, by \eqref{eq:Utheta},
\begin{equation*}
U_\ell^{i}F=\ell^{i}\theta U_\ell^{i}G+\ell^a U_\ell^{i}C,    
\end{equation*}
which implies the third condition. Conversely, the third condition implies
$\ell^{-i}U_\ell^{i}F\in\mathcal M_k(\Z_\ell)$ for $0\le i\le a$.
By \Cref{sec2:operators}, every summand $V_\ell^{i}\mathcal{R}_{-1}(\ell^{-i}U_\ell^{i}F)$ in \eqref{sec2:canonical-preimage} therefore has weight
$k-2$ and $\ell$-integral coefficients. Iterating $\theta V_\ell=\ell V_\ell\theta$ in \eqref{eq:Utheta} gives
$\theta V_\ell^{i}=\ell^{i}V_\ell^{i}\theta$ for every $i\ge0$. Together with
\eqref{sec2:I-identities}, this yields
\begin{align*}
 \theta V_\ell^{i}\mathcal{R}_{-1}(\ell^{-i}U_\ell^{i}F)
 &=\ell^{-i}\ell^{i}V_{\ell}^{i}\theta\mathcal{R}_{-1}(U_{\ell}^{i}F)\\
 &=V_{\ell}^{i}(1-V_{\ell}U_{\ell})(U_{\ell}^{i}F)\\
 &=V_\ell^{i}U_\ell^{i}F-V_\ell^{i+1}U_\ell^{i+1}F.
\end{align*}
Therefore,
\begin{equation*}
     \theta G_{a}(F)=\sum_{i=0}^{a-1}\theta V_\ell^{i}\mathcal{R}_{-1}(\ell^{-i}U_\ell^{i}F)=F-V_\ell^aU_\ell^aF,
\end{equation*}
which implies the first condition since $V_\ell^aU_\ell^aF\in\ell^{a}\Z_{\ell}[[q]]$ under the third condition.
\end{proof}

For $\ell=5$, \cref{thm:U511} and
\cref{sec2:theta-criterion} imply the following theorem.
\begin{theorem}\label{thm:511M}
Fix an integer $k\ge1$ and put
\begin{equation*}
 h_k=\left\lceil\frac k2\right\rceil,
 \qquad r_{5,k}=\frac{5^{2h_k}-1}{24}.
\end{equation*} 
Then
\begin{equation*}
 p(5^t n+\beta_5(t))\equiv0\pmod{5^t}
                 \quad(n\ge0,\ 1\le t\le k)
 \end{equation*}
if and only if there exists $G_{5,k}\in\mathcal M_{12r_{5,k}-2}(\Z_5)$
such that
\begin{equation*}
    \theta G_{5,k}\equiv\Delta^{r_{5,k}}\pmod{5^k}.
\end{equation*}
\end{theorem}

\subsection{Reduction to weight \texorpdfstring{$-2$}{-2}}
The solutions sought in \Cref{thm:511M} have
large weights. Working modulo powers of $5$, we prove that we just need to seek
solutions in the space $\mathcal{M}_{-2}(\Z_{5})$.
We first justify division by a suitable power of $\Delta$. For a formal power series 
\[
F=\sum_{n=0}^{\infty}a_{n}q^{n},
\]
define 
\[
\operatorname{ord}_{q}F:=\min\{n\ge 0:a_{n}\ne0\},
\]
and set $\operatorname{ord}_{q}(0)=+\infty$.
\begin{lemma}\label{sec2:Delta-division}
Fix an integer $r\ge1$, and suppose that $F\in\mathcal M_k(\Z_\ell)$ and
$\operatorname{ord}_qF\ge r$. Then
\[
 F/\Delta^r\in\mathcal M_{k-12r}(\Z_\ell).
\]
\end{lemma}
\begin{proof}
The assertion is immediate for $F=0$, so assume that $F\ne0$.
Since $F$ is $\ell$-integral and $\operatorname{ord}_qF\ge r$,
we have $q^{-r}F\in\Z_\ell[[q]]$. Also,
\[
 \Delta^r=q^rE^{24r}(q),
\]
where $E^{24r}(q)$ has integral coefficients and constant coefficient
$1$. Its formal inverse therefore has integral coefficients, and
\[
 \frac{F}{\Delta^r}=q^{-r}F\,E^{-24r}(q)\in\Z_\ell[[q]].
\]

By \cref{sec2:Serre-definition}, choose level-one modular forms
$F_i\in M_{K_i}(\Q)$ such that $F_i\to F$
and $K_i\to k$. After discarding finitely many terms, we
may assume that every $F_i$ is $\ell$-integral and nonzero.

Since $E_{\ell-1}\equiv1\pmod\ell$, repeated application of
\cref{lemma:lift} gives
\[
 E_{\ell-1}^{\ell^i}\equiv1\pmod{\ell^{i+1}}.
\]
For each $i$, choose a nonnegative integer $m_i$ such that
\[
 K_i^*=K_i+(\ell-1)m_i\ell^i\ge12r+4+i.
\]
Then $F_i^*=F_iE_{\ell-1}^{m_i\ell^i}$ is an $\ell$-integral
modular form of weight $K_i^*$ and satisfies
$F_i^*\equiv F_i\pmod{\ell^{i+1}}$. Thus $F_i^*\to F$. Since $K_i^*-K_i\in(\ell-1)\ell^i\Z$, we have $K_i^*\to k$ in $X_\ell$. Replacing $F_i$ by
$F_i^*$, we may assume that $K_i\ge12r+4+i$.

Fix $b\ge1$ and choose an index $i=i(b)\ge b$ such that
$F_i\equiv F\pmod{\ell^b}$. For each $0\le j<r$, the integer
$N_j=K_i-12j$ is even and at least $4$. If $N_j\equiv0\pmod4$,
take $u_j=N_j/4$ and $v_j=0$. If $N_j\equiv2\pmod4$, then
$N_j\ge6$, and we take $u_j=(N_j-6)/4$ and $v_j=1$. In both
cases $u_j$ and $v_j$ are nonnegative integers and
$4u_j+6v_j=K_i-12j$. Therefore
\[
 P_j=\Delta^jQ^{u_j}R^{v_j}=q^j+O(q^{j+1})
\]
is an $\ell$-integral modular form of weight $K_i$.

Set $G_0=F_i$. Suppose that $0\le j<r$ and that $G_j$ is an
$\ell$-integral modular form of weight $K_i$ with
\[
 G_j\equiv F\pmod{\ell^b},
 \qquad \operatorname{ord}_qG_j\ge j.
\]
Since the coefficient of $q^j$ in $F$ is zero, the coefficient
$c_j=[q^j]G_j$ belongs to $\ell^b\Z_\ell\cap\Q$. Define
\[
 G_{j+1}=G_j-c_jP_j.
\]
Since $P_j$ has leading term $q^j$, we have $\operatorname{ord}_qG_{j+1}\ge j+1$.
Also, $c_jP_j\equiv0\pmod{\ell^b}$, so
$G_{j+1}\equiv F\pmod{\ell^b}$. By induction, $G_r$ satisfies
\[
 G_r\equiv F\pmod{\ell^b},
 \qquad \operatorname{ord}_qG_r\ge r.
\]

Since $\Delta$ has no zeros in the upper half-plane,
$G_r/\Delta^r$ is holomorphic in the upper half-plane. At the unique cusp $\infty$, $\Delta$ has a simple zero and $G_r$ vanishes to order at
least $r$, so the quotient is holomorphic at the cusp as well.
It is therefore a modular form of weight $K_i-12r$.
Moreover, $G_r-F\in\ell^b q^r\Z_\ell[[q]]$, and hence
\[
 \frac{G_r}{\Delta^r}-\frac{F}{\Delta^r}
 =q^{-r}(G_r-F)E^{-24r}(q)
 \in\ell^b\Z_\ell[[q]].
\]
As $b\to\infty$, the quotients $G_r/\Delta^r$ converge to $F/\Delta^r$.
Since $i(b)\ge b$, their weights $K_{i(b)}-12r$ tend to $k-12r$
in $X_\ell$. Thus $F/\Delta^r\in\mathcal M_{k-12r}(\Z_\ell)$.
\end{proof}

For a prime $\ell$, define the first-order differential operator
\begin{equation}\label{sec2:L}
 \mathcal L=P-24\theta:
 \mathcal M_{-2}(\Q_\ell)\longrightarrow\mathcal M_0(\Q_\ell),
\end{equation}
where $P$ acts by multiplication. Note that $\mathcal{L}$ preserves $\ell$-integrality.

\begin{proposition}\label{sec2:scalar-L}
Let $\ell\ge5$ be a prime and let $a\ge1$ be an integer, put
\[
r=(\ell^{2\lceil a/2\rceil}-1)/24,
\]
and let
$c\in\Z_\ell$. Then the following conditions are equivalent.
\begin{enumerate}
\item $\theta G\equiv c\Delta^r\pmod{\ell^a}$ is solvable in $\mathcal M_{12r-2}(\Z_\ell)$.
\item $\mathcal LH\equiv c\pmod{\ell^a}$ is solvable in $\mathcal M_{-2}(\Z_\ell)$.
\item $\mathcal LH\equiv c\pmod{\ell^a}$ is solvable in $\Z_\ell[[q]]$.
\end{enumerate}
\end{proposition}
\begin{proof}
Let $m=2\lceil a/2\rceil$. Using $24r+1=\ell^m$ and
\eqref{eq:theta-Delta}, we obtain, for any formal power series $H$,
\begin{align}
\theta(-24\Delta^rH)&=-24rPH\Delta^{r}-24\Delta^{r}\theta H\notag\\
 &=\Delta^{r}(-24rPH-24\theta H)\notag\\
 &=\Delta^{r}(PH-\ell^{m}PH-24\theta H)\notag\\
   &=\Delta^r(\mathcal LH-\ell^mPH).\label{sec2:Delta-transfer}
\end{align}
Thus (2) implies (1) since $m\ge a$, and trivially (2) implies (3).
If either (1) or (3) holds, by \eqref{sec2:Delta-transfer} in case
(3), there is a formal power series $G\in\Z_{\ell}[[q]]$ such that
\begin{equation*}
\theta G\equiv c\Delta^r\pmod{\ell^a}.
\end{equation*}
We apply \cref{sec2:theta-criterion} and replace that preimage $G$
by
\begin{equation*}
  G_a(c\Delta^r)
   =\sum_{j=0}^{a-1}V_\ell^j\mathcal{R}_{-1}(\ell^{-j}U_\ell^{j}c\Delta^r). 
\end{equation*}
Since $\operatorname{ord}_{q}G_{a}(c\Delta^r)\ge r$, \Cref{sec2:Delta-division} allows us to set
\begin{equation*}
H=-G_{a}(c\Delta^r)/(24\Delta^r),    
\end{equation*}
 which belongs to $\mathcal{M}_{-2}(\Z_{\ell})$. Substituting this $H$ into \eqref{sec2:Delta-transfer}, we have
\begin{equation*}
    \theta(-24\Delta^{r}H)=\theta(G_{a}(c\Delta^{r}))=\Delta^{r}(\mathcal{L}H-\ell^{m}PH)\equiv\Delta^{r}\mathcal{L}H\pmod{\ell^{a}}.
\end{equation*}
Since $\theta(G_{a}(c\Delta^{r}))\equiv c\Delta^{r}\pmod{\ell^{a}}$, we obtain
\begin{equation}\label{LH-c}
 \Delta^{r}(\mathcal{L}H-c)\equiv 0\pmod{\ell^{a}}.   
\end{equation}
Dividing both sides of \eqref{LH-c} by $\Delta^{r}$ does not change the $\ell$-adic valuation. Thus we get
$\mathcal LH\equiv c\pmod{\ell^a}$.
\end{proof}

By \cref{thm:511M} and \cref{sec2:scalar-L} with $c=1,a=k$, we obtain the following theorem.
\begin{theorem}\label{L511}
    For each integer $k\ge1$,
\begin{equation*}
 p(5^t n+\beta_5(t))\equiv0\pmod{5^t}
                 \quad(n\ge0,\ 1\le t\le k)
\end{equation*}
if and only if there exists $H_{5,k}\in\mathcal M_{-2}(\Z_5)$
such that
\begin{equation*}
    \mathcal L H_{5,k}\equiv1\pmod{5^k}.
\end{equation*}
\end{theorem}

To construct solutions to this congruence, we first describe
the space $\mathcal M_{-2}(\Z_5)$.

For a variable $x$, the Tate algebra over $\Q_\ell$ is
\[
 \Q_\ell\langle x\rangle
 =\left\{\sum_{n=0}^{\infty}b_nx^n:
       b_n\in\Q_\ell,\quad
       v_\ell(b_n)\longrightarrow+\infty\right\}.
\]
Its integral subalgebra is
\[
 \Z_\ell\langle x\rangle
 =\left\{\sum_{n=0}^{\infty}b_nx^n:
       b_n\in\Z_\ell,\quad
       v_\ell(b_n)\longrightarrow+\infty\right\}.
\]

For any of these series 
\[
F=\sum_{n=0}^{\infty} b_nx^n,
\]
define its Gauss
valuation and Gauss norm by
\[
 v_{\mathrm G}(F)=\inf_n v_\ell(b_n),\qquad
 \|F\|_{\mathrm G}=\sup_n|b_n|_\ell
                  =\ell^{-v_{\mathrm G}(F)},
\]
where $|b_{n}|_\ell=\ell^{-v_\ell(b_{n})}$, with
$v_{\mathrm G}(0)=+\infty$ and $\|0\|_{\mathrm G}=0$.
The integral Tate algebra $\Z_\ell\langle x\rangle$ is the $\ell$-adic
completion of $\Z_\ell[x]$ \cite[\S7.3]{Bosch2014}. It is complete
for the Gauss norm, which induces the $\ell$-adic topology.
For every integer $a\ge1$, coefficientwise reduction modulo $\ell^a$
gives a polynomial since $v_\ell(b_n)\to+\infty$. Every polynomial over
$\Z_\ell/\ell^a\Z_\ell$ lifts to a polynomial over $\Z_\ell$, and the
kernel of reduction is $\ell^a\Z_\ell\langle x\rangle$. Hence
\[
 \Z_\ell\langle x\rangle/\ell^a\Z_\ell\langle x\rangle
   \simeq(\Z_\ell/\ell^a\Z_\ell)[x].
\]
The Gauss norm satisfies
\[
 \|F+C\|_{\mathrm G}\le
       \max\{\|F\|_{\mathrm G},\|C\|_{\mathrm G}\},
 \qquad
 \|FC\|_{\mathrm G}=\|F\|_{\mathrm G}\|C\|_{\mathrm G},
\]
whenever $F,C$ both belong to $\Z_{\ell}\langle x\rangle$.
For Tate algebras and their Gauss norms, see
\cite[\S2.2]{Bosch2014}.

\begin{proposition}\label{propsec2:coordinates}
Put
\begin{equation}\label{table}
 z=\frac{\Delta}{Q^3},\qquad f_5=\frac{R}{Q^2}.
\end{equation}
Substitution $z=z(q)$ identifies $\Z_5\langle z\rangle$
isometrically with a subalgebra of $\Z_5[[q]]$, and under this
identification
\begin{equation}\label{sec2:coordinate-spaces}
 \mathcal M_0(\Z_5)=\Z_5\langle z\rangle,\qquad
 \mathcal M_{-2}(\Z_5)=f_5\Z_5\langle z\rangle.
\end{equation}
In particular, for every integer $a\ge1$ and every
$H\in\mathcal M_{-2}(\Z_5)$, there is a polynomial
$A_a(z)\in\Z_5[z]$ such that
\begin{equation}\label{finiteH}
 H\equiv f_5(q)A_a(z(q))\pmod{5^a}.
\end{equation}
\end{proposition}
\begin{proof}
Since $\Delta=q+O(q^2)$ and $Q\in1+q\Z_5[[q]]$, we have
$z(q)=q+O(q^2)$ with coefficients in $\Z_5$. Let
$B(z)\in\Z_5[z]$ be nonzero, and put $h=v_{\mathrm G}(B)$.
In the reduction of $5^{-h}B(z)$ modulo $5$, let $j$ be the least
exponent with a nonzero coefficient. In the reduction of
$5^{-h}B(z(q))$ modulo $5$, the coefficient of $q^j$ equals the
coefficient of $z^j$ in the reduction of $5^{-h}B(z)$ modulo $5$,
since $z^{i}(q)=q^i+O(q^{i+1})$ for every $i\ge0$.
It follows that
\begin{equation}\label{sec2:coordinate-isometry}
 v_5(B(z(q)))=v_{\mathrm G}(B).
\end{equation}
By completeness of $\Z_5[[q]]$ for the norm in \eqref{norm},
substitution extends to an isometric embedding of
$\Z_5\langle z\rangle$. Since both $f_5$ and $f_5^{-1}$ belong to
$1+q\Z_5[[q]]$, multiplication by either series does not
increase the coefficient norm. So multiplication by $f_5$
is also an isometry.

Since $Q\equiv1\pmod5$,
iterating \cref{lemma:lift} gives $Q^{5^m}\equiv1\pmod{5^{m+1}}$
for every integer $m\ge0$. Hence
\[
 Q^{5^m-1}-Q^{-1}=Q^{-1}(Q^{5^m}-1)\longrightarrow0.
\]
The classical modular forms $Q^{5^m-1}$ have weights
$4(5^m-1)\to-4$ in $X_5$. Thus $Q^{-1}$ is an integral
$5$-adic modular form of weight $-4$, and consequently
\[
z=\frac{\Delta}{Q^3}\quad \text{and}\quad f_5=\frac{R}{Q^2}
\]
have weights
$0$ and $-2$, respectively. Polynomial approximation in the
Gauss norm and completeness of the integral weight spaces now give
\[
 \Z_5\langle z\rangle\subseteq\mathcal M_0(\Z_5),\qquad
 f_5\Z_5\langle z\rangle\subseteq\mathcal M_{-2}(\Z_5).
\]

For the reverse inclusions, let $\varepsilon\in\{0,1\}$ and
$H\in\mathcal M_{-2\varepsilon}(\Z_5)$. The claim is immediate for
$H=0$. For each integer $a\ge1$, choose a classical level-one form
$G\in M_K(\Q)$ satisfying
\begin{equation}\label{sec2:weight-approximation}
 G\equiv H\pmod{5^a},\qquad K\equiv-2\varepsilon\pmod{4\cdot5^{a-1}}.
\end{equation}
This is possible by \cref{sec2:Serre-definition,sec2:weight-exists}.
The first congruence implies that $G$ is $5$-integral. If needed,
multiplication by $Q^{N5^{a-1}}$ for a sufficiently large integer
$N\ge0$ gives $K\ge6\varepsilon$ and preserves both congruences,
since $Q^{5^{a-1}}\equiv1\pmod{5^a}$.

Put $n=(K-6\varepsilon)/4$, which is a nonnegative integer by
\eqref{sec2:weight-approximation}. The space $M_K(\Q)$ is spanned
by monomials $Q^uR^v$ of weight $K$ \cite[\S1.1]{Serre1973}. The equation $4u+6v=K=4n+6\varepsilon$ implies $v\equiv\varepsilon\pmod2$,
so $v=\varepsilon+2b$ for some integer $b\ge0$ and $u+3b=n$.
Expanding $R^{2b}=(Q^3-1728\Delta)^b$ by \eqref{eq:Delta-QR} shows that
the forms
\begin{equation}\label{basis1}
 \Delta^i R^\varepsilon Q^{n-3i},
 \qquad 0\le i\le\left\lfloor\frac n3\right\rfloor,
\end{equation}
span $M_K(\Q)$. Since $\Delta^i R^\varepsilon Q^{n-3i}=q^i+O(q^{i+1})\in\Z[[q]]$,
these forms are linearly independent and hence form a basis of $M_K(\Q)$.
Writing $G$ in this basis and comparing coefficients of $q^i$ inductively
for $i=0,1,\dots,\lfloor n/3\rfloor$ shows that all coordinates of $G$
belong to $\Z_5$.

For each basis element we have
\[
 \Delta^i R^\varepsilon Q^{n-3i}
   =f_5^\varepsilon Q^{n+2\varepsilon}z^i.
\]
Thus $G=f_5^\varepsilon Q^{n+2\varepsilon}A_a(z)$ for some
$A_a(z)\in\Z_5[z]$. Since
$n+2\varepsilon=(K+2\varepsilon)/4$ is divisible by $5^{a-1}$,
we have $Q^{n+2\varepsilon}\equiv1\pmod{5^a}$. Therefore
\[
 H\equiv f_5^{\varepsilon}(q) A_a(z(q))\pmod{5^a}.
\]
This gives \eqref{finiteH} when $\varepsilon=1$.

For any integers $a,b\ge1$, \eqref{sec2:coordinate-isometry} and the
isometry of multiplication by $f_5^\varepsilon$ give
\[
 \|A_a-A_b\|_{\mathrm G}
   =\|f_5^\varepsilon(A_a-A_b)(z(q))\|_5
   \le5^{-\min\{a,b\}}.
\]
The polynomials $A_a$ therefore converge to an element
$A\in\Z_5\langle z\rangle$. By continuity of the isometric map
$B\mapsto f_5^\varepsilon(q)B(z(q))$, passing to the limit as
$a\to\infty$ gives $H=f_5^{\varepsilon}(q) A(z(q))$, proving the
reverse inclusions for both weights.
\end{proof}
\begin{remark}
The weight-zero Tate algebra $\Q_{5}\langle z\rangle$ is also stated
explicitly in \cite[\S1.4(c)]{Serre1973},
with $z=1/j$, where $j=Q^{3}/\Delta$.  
\end{remark}

%% file: sections/section4_p5.tex
\section{The case \texorpdfstring{$\ell=5$}{ell=5}}
\label{p5:section}
For clarity, throughout the section, we will distinguish series in $q$ from series in $z$.

We will show that for every integer $j\ge1$, there is a $5$-adic modular form
$H_{5,j}(q)$ of weight $-2$ satisfying
\begin{equation}\label{LH5j}
    \mathcal{L}H_{5,j}(q)\equiv 1\pmod{5^j},
\end{equation}
where $\mathcal{L}=P(q)-24\theta$.

For a fixed $j\ge 1$, by \cref{propsec2:coordinates} and \eqref{finiteH}, if the above $H_{5,j}(q)$ exists, then there exists a polynomial $A_{5,j}(z)\in\Z_{5}[z]$ such that
\begin{equation}\label{H5j}
    H_{5,j}(q)\equiv f_{5}(q)A_{5,j}(z(q))\pmod{5^{j}},
\end{equation}
where
\begin{equation*}
    f_{5}(q)=\frac{R(q)}{Q^{2}(q)},\qquad z(q)=\frac{\Delta(q)}{Q^{3}(q)}.
\end{equation*}
\eqref{LH5j} and \eqref{H5j} will imply
\begin{equation*}
 \mathcal{L}(f_{5}(q)A_{5,j}(z(q)))\equiv 1\pmod{5^{j}}.   
\end{equation*}


Combining this with \Cref{L511}, we have the following theorem.
\begin{theorem}\label{p5tn}
For each integer $t\ge 1$, let $\beta_{5}(t)$ be the unique
integer satisfying
\[
    0\le\beta_{5}(t)<5^{t} \quad\text{and}\quad24\beta_{5}(t)\equiv1\pmod{5^{t}}.
\]
Then
\begin{equation*}
p(5^{t}n+\beta_{5}(t))\equiv0\pmod{5^{t}} \qquad (n\ge0,\ t\ge1)
\end{equation*}
if and only if 
for every integer $j\ge1$, there is a polynomial $A_{5,j}(z)\in\Z_{5}[z]$ such that
\begin{equation*}
    \mathcal{L}(f_{5}(q)A_{5,j}(z(q)))\equiv 1\pmod{5^{j}},
\end{equation*}
where
\begin{equation*}
   \mathcal{L}=P(q)-24\theta,\qquad f_{5}(q)=\frac{R(q)}{Q^{2}(q)},\qquad z(q)=\frac{\Delta(q)}{Q^{3}(q)}.
\end{equation*}
\end{theorem}

For a fixed integer $j\in\Z_{\ge1}$, we want to solve the above congruence
\begin{equation}\label{sec3:5equation}
    \mathcal{L}(f_{5}(q)A_{5,j}(z(q)))\equiv 1\pmod{5^{j}},
\end{equation}
for $A_{5,j}(z)\in \Z_{5}[z]$. But we first study this congruence in $\Q_{5}[[q]]$.

\subsection{The formal change of coordinates from \texorpdfstring{$q$ to $z$}{q to z}}
Since 
\begin{equation*}
    z(q)=\frac{\Delta(q)}{Q^{3}(q)}=q+O(q^{2})\in q\Z[[q]],
\end{equation*}
it has a unique compositional inverse with integral coefficients
\begin{equation*}
    q=q(z)=z+O(z^{2})\in z\Z[[z]],
\end{equation*}
which satisfies
\begin{align*}
    &z(q(z))=z,\\
    &q(z(q))=q.
\end{align*}
Both substitutions
\begin{align}
    &z\longmapsto z(q),\label{zq}\\
    &q\longmapsto q(z),\label{qz}
\end{align}
preserve $5$-integrality and coefficientwise
congruences. To verify this, let
\[
 F(z)=\sum_{m=0}^{\infty}a_mz^m\in \Z_{5}[[z]].
\]
Since $z^{m}(q)$ has order $m$ in $q$, we have
\begin{equation}\label{sec3:coeff}
  [q^n]F(z(q))
 =\sum_{m=0}^{n}a_m[q^n]z^{m}(q).  
\end{equation}
This is a finite sum, and each coefficient
$[q^n]z^{m}(q)$ belongs to $\mathbb Z_5$.
Consequently, substitution \eqref{zq} sends
$\mathbb Z_5[[z]]$ into $\mathbb Z_5[[q]]$.
The same argument applies to the inverse substitution \eqref{qz}.

For a formal power series
\begin{equation*}
 F(x)=\sum_{n=0}^{\infty}a_{n}x^{n}  
\end{equation*}
with bounded coefficients in
$\mathbb Q_5$, write
\[
 v_5(F)=\inf_{n\ge0}v_5(a_n),
 \qquad v_5(0)=+\infty.
\]
Here $v_5(F)$ denotes the coefficient valuation.
The preceding coefficient formula \eqref{sec3:coeff} gives
\[
 v_5\bigl(F(z(q))\bigr)\ge v_5(F).
\]
If we let $G(q)=F(z(q))$, then $G(q(z))=F(z)$.
Applying the same inequality to the inverse substitution yields
\[
 v_5(F)=v_5\bigl(G(q(z))\bigr)\ge v_5(G).
\]
Combining these inequalities, we obtain
\begin{equation*}
v_5\bigl(F(z(q))\bigr)=v_5(F).
\end{equation*}
Thus both substitutions preserve the coefficient valuation
and the coefficient norm
$\|F\|_5=5^{-v_5(F)}$.

In particular, $F(z)\in\Z_5[[z]]$ if and only if
$F(z(q))\in\Z_5[[q]]$, and for every integer $a\ge1$, we have
$F_1(z)\equiv F_2(z)\pmod{5^a}$ if and only if
$F_1(z(q))\equiv F_2(z(q))\pmod{5^a}$.

We may therefore apply the inverse substitution. For a fixed integer $j\in\Z_{\ge1}$ and any polynomial $A_{5,j}(z)\in\Z_{5}[z]$,
\begin{equation*}
 \mathcal{L}(f_{5}(q)A_{5,j}(z(q)))\equiv 1\pmod{5^{j}} 
\end{equation*}
is equivalent to
\begin{equation*}
    \mathcal{L}(f_{5}(q)A_{5,j}(z(q)))\big|_{q=q(z)}\equiv 1\pmod{5^{j}}.
\end{equation*}
We will then study the congruence
\begin{equation}\label{sec3:study}
\mathcal{L}(f_{5}(q)A(z(q)))\big|_{q=q(z)}\equiv 1\pmod{5^{j}} 
\end{equation}
for a fixed integer $j\ge1$ and formal power series $A(z)\in\Q_{5}[[z]]$.

Set
\begin{equation*}
 W(z)=P(q(z))f_{5}(q(z)),\qquad
 D(z)=1-1728z.
\end{equation*}
By \eqref{eq:Delta-QR}, we have
\[
 D(z(q))=\frac{R^{2}(q)}{Q^{3}(q)}=\frac{R(q)}{Q(q)}f_{5}(q).
\]
By \eqref{eq:theta-Delta} and \eqref{eq:theta-Q}, we obtain
\begin{align*}
  &\theta z(q)=\theta\frac{\Delta(q)}{Q^{3}(q)}\\
  &=\frac{P(q)\Delta(q)Q^{3}(q)
    -3\Delta(q)Q^{2}(q)\Bigl(\bigl(P(q)Q(q)-R(q)\bigr)/3\Bigr)}
    {Q^{6}(q)}\\
  &=\frac{P(q)\Delta(q)Q^{3}(q)-P(q)\Delta(q)Q^{3}(q)
    +R(q)\Delta(q)Q^{2}(q)}{Q^{6}(q)}\\
  &=\frac{R(q)}{Q(q)}\cdot\frac{\Delta(q)}{Q^{3}(q)}
    =\frac{R(q)}{Q(q)}z(q).
\end{align*}
By \eqref{eq:theta-Q} and \eqref{eq:theta-R}, we also obtain
\begin{align*}
  &\theta\bigl(f_{5}(q)\bigr)\big|_{q=q(z)}
    =\theta\left(\frac{R(q)}{Q^{2}(q)}\right)\bigg|_{q=q(z)}\\
  &=\Biggl[
    \frac{\bigl((P(q)R(q)-Q^{2}(q))/2\bigr)Q^{2}(q)
    -2Q(q)R(q)\bigl(P(q)Q(q)-R(q)\bigr)/3}{Q^{4}(q)}
    \Biggr]\Bigg|_{q=q(z)}\\
  &=\Biggl[
    \frac{3\bigl(P(q)R(q)Q^{2}(q)-Q^{4}(q)\bigr)
    -4P(q)R(q)Q^{2}(q)+4Q(q)R^{2}(q)}{6Q^{4}(q)}
    \Biggr]\Bigg|_{q=q(z)}\\
  &=\Biggl[
    -\frac{P(q)R(q)}{6Q^{2}(q)}-\frac{1}{2}
    +\frac{2R^{2}(q)}{3Q^{3}(q)}
    \Biggr]\Bigg|_{q=q(z)}\\
  &=-\frac{W(z)}{6}-\frac{1}{2}+\frac{2D(z)}{3}.
\end{align*}
Define
\begin{equation*}
    \delta=z\frac{d}{dz}.
\end{equation*}
For any formal power series $A(z)\in\Q_{5}[[z]]$, we compute the left-hand side of \eqref{sec3:study} as follows:
\begin{align*}
   &\mathcal{L}\bigl(f_{5}(q)A(z(q))\bigr)\big|_{q=q(z)}\\
   &=\Bigl[\bigl(P(q)-24\theta\bigr)
       \bigl(f_{5}(q)A(z(q))\bigr)\Bigr]\Big|_{q=q(z)}\\
   &=\Bigl[P(q)f_{5}(q)A(z(q))
       -24\theta\bigl(f_{5}(q)A(z(q))\bigr)\Bigr]\Big|_{q=q(z)}\\
   &=W(z)A(z)-\Bigl[24\theta\bigl(f_{5}(q)\bigr)A(z(q))
       +24f_{5}(q)\bigl(\theta A(z(q))\bigr)\Bigr]\Big|_{q=q(z)}\\
   &=\bigl(5W(z)+12-16D(z)\bigr)A(z)
       -24\Biggl[f_{5}(q)\frac{R(q)}{Q(q)}(\delta A)(z(q))\Biggr]\Bigg|_{q=q(z)}\\
   &=\bigl(5W(z)+12-16(1-1728z)-24D(z)\delta\bigr)A(z)\\
   &=\bigl(-24D(z)\delta+5W(z)-4+27648z\bigr)A(z).
\end{align*}

Define the operator $\mathcal{T}$ by
\begin{equation}\label{defineT}
    \mathcal{T}A=\bigl(-24D(z)\delta+5W(z)-4+27648z\bigr)A(z),
\end{equation}
for any formal power series $A(z)\in \Q_{5}[[z]]$.

Then we have the identity
\begin{equation}\label{LtoT}
    \mathcal{L}\bigl(f_{5}(q)A(z(q))\bigr)\big|_{q=q(z)}=\mathcal{T}A(z),
\end{equation}
for any formal power series $A(z)\in \Q_{5}[[z]]$.

\subsection{Introducing
\texorpdfstring{$Q^{1/2}(q(z))$}{Q(q(z)) to the power 1/2}}
Recall that $W(z)$ in the definition \eqref{defineT} of the operator $\mathcal{T}$ is
\begin{equation*}
 W(z)=P(q(z))f_{5}(q(z))=\frac{P(q(z))R(q(z))}{Q^{2}(q(z))}.
\end{equation*}
Following a suggestion from ChatGPT (GPT-6.1 Sol), we eliminate $W(z)$
from the expression for $\mathcal{T}$ using the classical identity below.
It follows from the hypergeometric representation of $Q^{1/4}(q)$
\cite[Section~5.4, Eq.~(74), p.~64]{Zagier2008} (whose origin goes back
to R.~Fricke \cite{Fricke1916}; cf.~\cite{KanekoZagier1998})
together with Clausen's identity
\cite[Chapter~3, Exercise~17(d), p.~180]{AndrewsAskeyRoy1999}; see also
\cite[\S3, p.~8180]{Chudnovsky1989} for this series and
\cite{HuberSchultzYe2023} for related Ramanujan--Sato series.

\begin{lemma}\label{lem:Q-hypergeometric}
Let $j(q)=Q^{3}(q)/\Delta(q)=1/z(q)$. As formal power series in $\Q[[q]]$,
\begin{equation}\label{Q(q)1/2}
 \left(
   \sum_{n=0}^{\infty}
   \frac{(6n)!}{(3n)!(n!)^3}\,\frac{1}{j^{n}(q)}
 \right)^2
 =E_{4}(q)=Q(q).
\end{equation}
Taking the square root with constant term $1$ and
substituting $q=q(z)$ gives
\begin{equation}\label{C(z)}
 C(z):=Q^{1/2}(q(z))=\sum_{n=0}^{\infty}c_{n}z^{n}
 =\sum_{n=0}^{\infty}\frac{(6n)!}{(3n)!(n!)^3}z^n.
\end{equation}
\end{lemma}
Set
\begin{equation*}
    K(z)=\frac{\delta C(z)}{C(z)}.
\end{equation*}
Applying $\theta$ to
\begin{equation*}
    C^{2}(z(q))=Q(q),
\end{equation*}
gives
\begin{align*}
    \theta\bigl(C^{2}(z(q))\bigr)&=\theta Q(q)\\
    2C(z(q))\theta C(z(q))&=\theta Q(q)\\
    2C(z(q))\frac{R(q)}{Q(q)}(\delta C)(z(q))&=\theta Q(q)\\
    \frac{R(q)}{Q(q)}\cdot\frac{(\delta C)(z(q))}{C(z(q))}&=\frac{\theta Q(q)}{2Q(q)}.
\end{align*}
By \eqref{eq:theta-Q}, it follows that
\begin{equation*}
    K(z(q))=\frac{\theta Q(q)}{2R(q)}=\frac{P(q)Q(q)-R(q)}{6R(q)},
\end{equation*}
and
\begin{equation*}
    \frac{W(z(q))}{D(z(q))}=\frac{P(q)R(q)/Q^{2}(q)}{R^{2}(q)/Q^{3}(q)}=\frac{P(q)Q(q)}{R(q)}=1+6K(z(q)).
\end{equation*}
Substituting $q=q(z)$ into the above identity gives
\begin{equation*}
    W(z)=D(z)\bigl(1+6K(z)\bigr).
\end{equation*}
The operator $\mathcal{T}$ in \eqref{defineT} becomes
\begin{align*}
    \mathcal{T}A(z)&=\bigl(-24D(z)\delta+5W(z)-4+27648z\bigr)A(z)\\
    &=\bigl(-24D(z)\delta+5D(z)+30D(z)K(z)-4+27648z\bigr)A(z)\\
    &=\bigl(-24D(z)\delta+5(1-1728z)+30D(z)K(z)-4+27648z\bigr)A(z)\\
    &=\bigl(-24D(z)\delta+1+19008z+30D(z)K(z)\bigr)A(z).
\end{align*}
Define the operator $\mathcal{B}$ by
\begin{equation*}
    \mathcal{B}A(z)=\bigl(-24D(z)\delta+1+19008z\bigr)A(z),
\end{equation*}
for any formal power series $A(z)\in \Q_{5}[[z]]$. Then we have
\begin{equation*}
    \mathcal{T}=\mathcal{B}+30D(z)K(z).
\end{equation*}
Since $C(z)\in 1+z\Q_5[[z]]$, its fractional power $C^{\alpha}(z)$, for $\alpha\in\Q$, is defined
by the formal binomial expansion
\[
 C^{\alpha}(z)
 :=\sum_{m=0}^{\infty}\binom{\alpha}{m}(C(z)-1)^m
 \in 1+z\Q_5[[z]].
\]
Recall that $K(z)=\delta C(z)/C(z)$. The formal chain rule gives
\[
 \delta\bigl(C^{5/4}(z)\bigr)
 =\frac54 C^{1/4}(z)\delta C(z)
 =\frac54 C^{5/4}(z)K(z).
\]
Therefore, for every $A(z)\in\Q_5[[z]]$,
\begin{align*}
 \mathcal T\bigl(C^{5/4}(z)A(z)\bigr)
 &=\bigl(-24D(z)\delta+1+19008z+30D(z)K(z)\bigr)
      \bigl(C^{5/4}(z)A(z)\bigr)\\
 &=-24D(z)\left(
      C^{5/4}(z)\delta A(z)
      +\frac54 C^{5/4}(z)K(z)A(z)
    \right)\\
 &\qquad
    +\bigl(1+19008z+30D(z)K(z)\bigr)C^{5/4}(z)A(z)\\
 &=C^{5/4}(z)\Bigl(
      -24D(z)\delta A(z)-30D(z)K(z)A(z)\\
 &\hspace{5em}
      +\bigl(1+19008z+30D(z)K(z)\bigr)A(z)
    \Bigr)\\
 &=C^{5/4}(z)
      \bigl(-24D(z)\delta+1+19008z\bigr)A(z)\\
 &=C^{5/4}(z)\mathcal B A(z).
\end{align*}
Since $C^{-5/4}(z)\in \Q_{5}[[z]]$ is the inverse of $C^{5/4}(z)$ in $\Q_{5}[[z]]$, we have the following lemma.
\begin{lemma}\label{TB}
    For any formal power series $A(z)\in \Q_{5}[[z]]$,
    \begin{equation*}
        \mathcal{T}\bigl(C^{5/4}(z)A(z)\bigr)=C^{5/4}(z)\mathcal{B} A(z),
    \end{equation*}
    and $\mathcal{T}\bigl(C^{5/4}(z)A(z)\bigr)=1$ if and only if
    $\mathcal{B}(A(z))=C^{-5/4}(z)$.
\end{lemma}

\subsection{\texorpdfstring{$5$}{5}-adic valuation estimate}
On the monomial $z^n$,
\begin{align}
\mathcal{B}(z^{n})&=-24D(z)\delta z^{n}+z^{n}+19008z^{n+1} \notag\\
&=-24(1-1728z)nz^{n}+z^{n}+19008z^{n+1}\notag\\
&=(1-24n)z^{n}+1728(24n+11)z^{n+1}\label{Bzn}.
\end{align}
By induction, the unique formal power series solution of $\mathcal{B}A(z)=1$ in $\Q_{5}[[z]]$ is
\begin{equation}\label{BS=1}
    A(z)=\sum_{n=0}^{\infty}b_{n}z^{n},\quad b_{0}=1,\quad b_{n}=1728^{n}\prod_{r=1}^{n}\frac{24r-13}{24r-1}\quad(n\ge1).
\end{equation}
Write the base-$5$ expansion of a nonnegative integer $n$ as
\begin{equation*}
    n=\sum_{r=0}^{\infty}n_{r}5^{r},\qquad 0\le n_{r}\le 4.
\end{equation*}
We define its number of nonzero digits $\kappa(n)$ by
\begin{equation*}
    \kappa(n)=\#\{r:n_{r}\ne 0\},\qquad\kappa(0)=0.
\end{equation*}
The function $\kappa(n)$ on $\Z_{\ge0}$ has the following properties.
\begin{lemma}\label{kappa}
    For any nonnegative integers $m$ and $n$, we have
    \begin{equation*}
        \kappa(n)\ge 1\quad(n\ge1),\quad\kappa(m+n)\le\kappa(m)+\kappa(n),\quad\kappa(5n)=\kappa(n).
    \end{equation*}
\end{lemma}
\begin{proof}
Write
\begin{equation*}
    n=\sum_{r=0}^{\infty}n_r5^r,\qquad 0\le n_r\le4.
\end{equation*}
If $n\ge1$, then $n_r\ne0$ for some $r$, so $\kappa(n)\ge1$.
Also, since $5n=\sum_{r=1}^{\infty}n_{r-1}5^r$, we have
\begin{equation*}
    \kappa(5n)=\sum_{r=1}^{\infty}\mathbf{1}_{n_{r-1}\ne0}
    =\sum_{r=0}^{\infty}\mathbf{1}_{n_r\ne0}
    =\kappa(n).
\end{equation*}

Write $m=\sum_{r=0}^{\infty}m_r5^r$ and
$m+n=\sum_{r=0}^{\infty}d_r5^r$ in base $5$. Let
$c_r\in\{0,1\}$ be the carry into position $r$, with $c_0=0$.
Then
\begin{equation*}
    m_r+n_r+c_r=d_r+5c_{r+1}.
\end{equation*}
For each $r\ge0$, we claim that
\begin{equation*}
    \mathbf{1}_{d_r\ne0}+c_{r+1}
    \le\mathbf{1}_{m_r\ne0}+\mathbf{1}_{n_r\ne0}+c_r.
\end{equation*}
If the right-hand side is at most $1$, then at most one of
$m_r,n_r,c_r$ is nonzero. Thus $m_r+n_r+c_r\le4$, so
$c_{r+1}=0$ and the inequality follows. If the right-hand side
is at least $2$, the inequality follows from
$\mathbf{1}_{d_r\ne0}+c_{r+1}\le2$.

Summing over $r\ge0$ gives
\begin{equation*}
    \kappa(m+n)+\sum_{r=0}^{\infty}c_{r+1}
    \le\kappa(m)+\kappa(n)+\sum_{r=0}^{\infty}c_r.
\end{equation*}
The two carry sums are finite and equal because $c_0=0$.
Hence $\kappa(m+n)\le\kappa(m)+\kappa(n)$.
\end{proof}
By the subadditivity of $\kappa$, the following $\Z_5$-module is closed under multiplication.
\begin{equation*}
    I_{\kappa}=\big\{\sum_{n=1}^{\infty}a_{n}z^{n}\in \Z_{5}[[z]]:v_{5}(a_{n})\ge \kappa(n),\quad\forall n\ge1\big\}.
\end{equation*}
The module $I_{\kappa}$ has the following property.
\begin{lemma}\label{Ikappa}
    If $h(z)=\sum_{n=1}^{\infty}h_{n}z^{n}\in I_{\kappa}$, we have
    \begin{equation*}
        (1+h(z))^{5}-1\in 5I_{\kappa}.
    \end{equation*}
\end{lemma}
\begin{proof}
    Write
    \begin{equation}\label{h(z)}
(1+h(z))^{5}-1=5h(z)+10h^{2}(z)+10h^{3}(z)+5h^{4}(z)+h^{5}(z).
    \end{equation}
Since $I_{\kappa}$ is a multiplicatively closed $\Z_{5}$-module, the first four terms on the right-hand side of \eqref{h(z)} belong to $5I_{\kappa}$. For each integer $k\ge1$, the coefficient of $z^{k}$ in $h^{5}(z)$ is
\begin{equation}\label{zkh}
    [z^{k}]h^{5}(z)=\sum_{\substack{n_{1}+\cdots+n_{5}=k\\n_{i}\ge1,i\in\{1,\ldots,5\}}}h_{n_{1}}\cdots h_{n_{5}}.
\end{equation}
Fix an integer $k\ge1$. We partition the ordered tuples 
\begin{equation*}
(n_{1},\ldots,n_{5})    
\end{equation*}
 satisfying the summation conditions in \eqref{zkh} into orbits under cyclic permutation. Since $5$ is a prime, every orbit has size $1$ or $5$. An orbit of size $5$, which contains a representative ordered tuple $(n_{1}',\ldots,n_{5}')$, contributes $5h_{n_{1}'}\cdots h_{n_{5}'}$ to the right-hand side of \eqref{zkh}. The $5$-adic valuation of $5h_{n_{1}'}\cdots h_{n_{5}'}$ satisfies, by definition of $I_{\kappa}$ and \cref{kappa},
\begin{equation*}
    v_{5}(5h_{n_{1}'}\cdots h_{n_{5}'})\ge 1+\sum_{i=1}^{5}\kappa(n_{i}')\ge 1+\kappa(k).
\end{equation*}
When $5\mid k$, an orbit of size $1$ which is a fixed ordered tuple $(n',\ldots,n')$, with $k=5n'$, contributes $h_{n'}^{5}$ to the right-hand side of \eqref{zkh}. The $5$-adic valuation of $h_{n'}^{5}$ satisfies, by \cref{kappa},
\begin{equation*}
    v_{5}(h_{n'}^{5})\ge5\kappa(n')=5\kappa(k)\ge 1+\kappa(k).
\end{equation*}
When $5\nmid k$, there is no orbit of size $1$. We have shown that $v_{5}([z^{k}]h^{5}(z))\ge1+\kappa(k)$, for every integer $k\ge1$. Then $h^{5}(z)\in 5I_{\kappa}$ and we complete the proof.
\end{proof}

For a fixed integer $N\ge0$, define the truncation of $C(z)$ by
\begin{equation*}
    C_{N}=\sum_{n=0}^{N}c_{n}z^{n},\quad c_{n}=\frac{(6n)!}{(3n)!(n!)^{3}}.
\end{equation*}
Now we give a $5$-adic valuation estimate for coefficients of $C(z)$ and $C_{N}(z)$.
\begin{lemma}\label{cn}
    For every integer $n\ge 0$, and any fixed integer $N\ge0$, we have
    \begin{equation}\label{c_n}
        v_{5}(c_{n})\ge\kappa(n),
    \end{equation}
    that is, $C-1\in I_{\kappa}$ and $C_{N}-1\in I_{\kappa}$.
\end{lemma}
\begin{proof}
    By Legendre's formula,
    \begin{equation}\label{Legendre}
        v_{5}(c_{n})=\sum_{j=1}^{\infty}\left(\left\lfloor \frac{6n}{5^{j}}\right\rfloor-\left\lfloor\frac{3n}{5^{j}}\right\rfloor-3\left\lfloor\frac{n}{5^{j}}\right\rfloor\right).
    \end{equation}
Write the base-$5$ expansion of $n$ as:
\begin{equation*}
    n=\sum_{j=0}^{\infty}n_{j}5^{j},\qquad 0\le n_{j}\le 4.
\end{equation*}
 Let $x_{j}=\{n/5^{j}\}$, and put $d_{j-1}=\lfloor5x_{j}\rfloor$. We have $n_{j-1}=d_{j-1}$. The $j$th term in \eqref{Legendre} is
 \begin{equation*}
     \left(\left\lfloor \frac{6n}{5^{j}}\right\rfloor-\left\lfloor\frac{3n}{5^{j}}\right\rfloor-3\left\lfloor\frac{n}{5^{j}}\right\rfloor\right)=\lfloor6x_{j}\rfloor-\lfloor3x_{j}\rfloor.
 \end{equation*}
 On the five intervals $[d/5,(d+1)/5),d\in\{0,1,2,3,4\}$, the minimum values of
\begin{equation*}
    \lfloor6x_{j}\rfloor-\lfloor3x_{j}\rfloor
\end{equation*}
are successively $0,1,1,2,2$, which are at least $\mathbf{1}_{d\ne 0}$, respectively. Then
\begin{equation*}
    v_{5}(c_{n})=\sum_{j=1}^{\infty}(\lfloor6x_{j}\rfloor-\lfloor3x_{j}\rfloor)\ge\sum_{j=1}^{\infty}\mathbf{1}_{d_{j-1}\ne0}=\sum_{j=0}^{\infty}\mathbf{1}_{n_{j}\ne0}=\kappa(n).
\end{equation*}
\end{proof}
For an integer $N\ge0$, set
\begin{equation*}
    g^{\pm}(z)=C^{\pm5/4}(z)=1+\sum_{k=1}^{\infty}g_{k}^{\pm}z^{k},\quad g^{\pm}_{N}(z)=C_{N}^{\pm5/4}(z)=1+\sum_{k=1}^{\infty}g_{N,k}^{\pm}z^{k}.
\end{equation*}
Note that we always take the branch with constant term $1$ by rational binomial expansion.
\begin{lemma}\label{gpm}For any fixed integer $N\ge0$, we have the following $5$-adic valuation estimate.
    \begin{equation*}
        g^{\pm}(z)-1\in 5I_{\kappa},\qquad g^{\pm}_{N}(z)-1\in 5I_{\kappa}.
    \end{equation*}
That is to say:
\begin{equation*}
    v_{5}(g^{\pm}_{k})\ge1+\kappa(k),\qquad v_{5}(g^{\pm}_{N,k})\ge 1+\kappa(k),
\end{equation*}
for every integer $k\ge1$.
\end{lemma}
\begin{proof}
Let $y=C^{5}(z)-1$. By \Cref{Ikappa} and \Cref{cn}, we have $y\in 5I_{\kappa}$. Since $\pm1/4\in\Z_{5}$, for any integer $j\ge1$,
\begin{equation*}
    \binom{\pm1/4}{j}\in\Z_{5}.
\end{equation*}
We have
\begin{equation*}
    g^{\pm}(z)=C^{\pm5/4}(z)=(1+y)^{\pm1/4}=1+\sum_{j=1}^{\infty}\binom{\pm1/4}{j}y^{j}.
\end{equation*}
Since $y^{j}\in5^{j}I_{\kappa}\subseteq 5I_{\kappa}$, and each coefficient $g^{\pm}_{k}$ of $g^{\pm}(z)$ involves only finitely many terms $y^{j}$, we conclude that $g^{\pm}(z)-1\in 5I_{\kappa}$. The proof of $g^{\pm}_{N}(z)-1\in 5I_{\kappa}$ is similar.
\end{proof}
We give a $5$-adic valuation estimate for the coefficients in \eqref{BS=1}.
\begin{lemma}\label{BS=15adicvaluation}
    For an integer $n\ge0$, set
    \begin{equation*}
       b_{0}=1,\qquad b_{n}=1728^{n}\prod_{r=1}^{n}\frac{24r-13}{24r-1}. 
    \end{equation*}
We have
\begin{equation*}
    b_{n}\in\Z_{5}.
\end{equation*}
Moreover
\begin{equation}\label{1-24nbn}
   v_{5}((1-24n)b_{n})\le\kappa(n). 
\end{equation}
\end{lemma}
\begin{proof}
The assertion for $b_0=1$ is immediate. For an integer $j\ge1$, put
$M_j=5^j$, and let $\rho_j,\eta_j$ be the least positive
residues satisfying
\begin{equation*}
    24\rho_j\equiv13\pmod{M_j},\qquad
    24\eta_j\equiv1\pmod{M_j}.
\end{equation*}
Since $M_j\equiv5\pmod{24}$ for odd $j$ and
$M_j\equiv1\pmod{24}$ for even $j$, we obtain
\begin{align*}
    \rho_j&=\frac{7M_j+13}{24},\qquad
    \eta_j=\frac{19M_j+1}{24}\qquad(j\text{ odd}),\\
    \rho_j&=\frac{11M_j+13}{24},\qquad
    \eta_j=\frac{23M_j+1}{24}\qquad(j\text{ even}).
\end{align*}
Indeed, these expressions are integers and satisfy the
required congruences. Moreover,
\begin{align*}
    \rho_j&>\frac{7M_j}{24}>\frac{M_j}{5},\\
    \eta_j-\rho_j&=\frac{M_j-1}{2}>0,\\
    \eta_j&\le\frac{23M_j+1}{24}<M_j.
\end{align*}
Thus $M_j/5<\rho_j<\eta_j<M_j$, so the displayed
representatives of residues are the least positive ones.

For $0<a<M_j$, the number of integers $r$ satisfying
$1\le r\le n$ and $r\equiv a\pmod{M_j}$ is
\begin{equation*}
    \left\lfloor\frac{n-a}{M_j}\right\rfloor+1.
\end{equation*}
The factors $24r-13$ and $24r-1$ are divisible by $5^j$
precisely when $r\equiv\rho_j\pmod{M_j}$ and
$r\equiv\eta_j\pmod{M_j}$, respectively.
Since $v_5(1728)=0$, it follows that
\begin{align*}
    v_5(b_n)
    &=\sum_{r=1}^n\bigl(v_5(24r-13)-v_5(24r-1)\bigr)\\
    &=\sum_{j=1}^{\infty}\left(
      \left\lfloor\frac{n-\rho_j}{M_j}\right\rfloor
      -\left\lfloor\frac{n-\eta_j}{M_j}\right\rfloor\right)
    \ge0.
\end{align*}
The inequality follows from $\rho_j<\eta_j$.
Therefore $b_n\in\Z_5$ for every $n\ge0$.

Now let $n\ge1$ and $w(n)=v_{5}((1-24n)b_{n})$. Multiplying $b_{n}$ by $1-24n$ cancels the
last denominator factor in $b_n$, giving
\begin{equation*}
    (1-24n)b_n
    =-1728^n
    \frac{\prod_{r=1}^{n}(24r-13)}
         {\prod_{r=1}^{n-1}(24r-1)},
\end{equation*}
where an empty product is interpreted as $1$.
Consequently,
\begin{equation*}
    w(n)=\sum_{j=1}^{\infty}\left(
    \left\lfloor\frac{n-\rho_j}{M_j}\right\rfloor
    -\left\lfloor\frac{n-1-\eta_j}{M_j}\right\rfloor\right).
\end{equation*}
For each $j$, write
\begin{equation*}
    n=h_jM_j+r_j,\qquad 0\le r_j<M_j.
\end{equation*}
Then
\begin{align}
    w(n)
    &=\sum_{j=1}^{\infty}\left(
      h_j+\left\lfloor\frac{r_j-\rho_j}{M_j}\right\rfloor
      -h_j-\left\lfloor\frac{r_j-1-\eta_j}{M_j}\right\rfloor\right)\notag\\
    &=\sum_{j=1}^{\infty}\left(
      \left\lfloor\frac{r_j-\rho_j}{M_j}\right\rfloor
      -\left\lfloor\frac{r_j-1-\eta_j}{M_j}\right\rfloor\right)\label{jthsummand}.
\end{align}
The first floor of \eqref{jthsummand} equals $0$ when $r_j\ge\rho_j$ and $-1$
otherwise. The second floor of \eqref{jthsummand} equals $-1$ when $r_j\le\eta_j$
and $0$ otherwise. Hence the $j$th summand of \eqref{jthsummand} equals $1$
precisely when
\begin{equation*}
    \rho_j\le r_j\le\eta_j,
\end{equation*}
and equals $0$ otherwise. In particular, both endpoints
are included.

Write the base-$5$ expansion of $n$ as
\begin{equation*}
    n=\sum_{i=0}^{\infty}n_i5^i,\qquad 0\le n_i\le4.
\end{equation*}
Since
\begin{equation*}
    r_j=\sum_{i=0}^{j-1}n_i5^i,
\end{equation*}
a nonzero $j$th summand of \eqref{jthsummand} implies
$r_j\ge\rho_j>5^{j-1}$, and therefore $n_{j-1}\ne0$.
Thus the number of nonzero summands of \eqref{jthsummand} is at most
the number of nonzero digits in the base-$5$ expansion of $n$, giving
\begin{equation*}
    w(n)\le\kappa(n).
\end{equation*}
\end{proof}

On account of \Cref{TB}, we want to solve the equation
\begin{equation*}
    {\mathcal{B}}(A(z))=C^{-5/4}(z)
\end{equation*}
for $A(z)\in\Q_{5}[[z]]$ first. We have the following proposition.
\begin{proposition}\label{BS=g}
    The unique solution $S(z)=\sum_{n=0}^{\infty}s_{n}z^{n}\in\Q_{5}[[z]]$ of
    \begin{equation*}
        \mathcal{B}S(z)=g^{-}(z)=1+\sum_{k=1}^{\infty}g^{-}_{k}z^{k},
    \end{equation*}
lies in $\Z_{5}[[z]]$. More precisely,
\begin{equation*}
    s_{n}=b_{n}\left(1+\sum_{k=1}^{n}\frac{g^{-}_{k}}{(1-24k)b_{k}}\right).
\end{equation*}
Similarly, for every integer $N\ge0$, the unique solution 
\begin{equation*}
S_{N}(z)=\sum_{n=0}^{\infty}s_{N,n}z^{n}\in\Q_{5}[[z]]    
\end{equation*}
of
    \begin{equation*}
        \mathcal{B}S_{N}(z)=g^{-}_{N}(z)=1+\sum_{k=1}^{\infty}g^{-}_{N,k}z^{k},
    \end{equation*}
lies in $\Z_{5}[[z]]$. More precisely,
\begin{equation*}
    s_{N,n}=b_{n}\left(1+\sum_{k=1}^{n}\frac{g^{-}_{N,k}}{(1-24k)b_{k}}\right).
\end{equation*}
\end{proposition}
\begin{proof}
    By \eqref{Bzn}, we have $s_{0}=1$, and for $n\ge1$,
    \begin{equation}\label{sng}
        (1-24n)s_{n}+1728(24n-13)s_{n-1}=g^{-}_{n}.
    \end{equation}
    Since the diagonal entries $1-24n$ are nonzero, $S(z)$ exists uniquely. By \eqref{BS=1},
    \begin{equation}\label{bn0}
        (1-24n)b_{n}+1728(24n-13)b_{n-1}=0.
    \end{equation}
    Dividing both sides of \eqref{sng} by $(1-24n)b_{n}$, and using \eqref{bn0} gives
    \begin{equation}\label{sbsb}
        \frac{s_{n}}{b_{n}}-\frac{s_{n-1}}{b_{n-1}}=\frac{g^{-}_{n}}{(1-24n)b_{n}}.
    \end{equation}
By \Cref{gpm} and \eqref{1-24nbn}, we have, for $n\ge1$,
\begin{equation*}
    v_{5}\left(\frac{g^{-}_{n}}{(1-24n)b_{n}}\right)\ge1+\kappa(n)-\kappa(n)=1.
\end{equation*}
 \Cref{BS=15adicvaluation} gives $b_{n}\in\Z_{5}$. Summing \eqref{sbsb} from $1$ to $n$ completes the proof of the case $\mathcal{B}S(z)=g^{-}(z)$. The proof of the case $\mathcal{B}S_{N}(z)=g^{-}_{N}(z)$ is similar.   
\end{proof}

\subsection{A partition identity}
First we solve the equation
\begin{equation}\label{LH=1formal}
    \mathcal{L}H(q)=1
\end{equation}
directly, where $H(q)\in\Q_{5}[[q]]$ is a formal power series. 

Taking the logarithmic derivative of $E(q)$, we have
\begin{align*}
    \frac{\theta E(q)}{E(q)}
    &=-\sum_{m=1}^{\infty}\frac{mq^m}{1-q^m}\\
    &=-\sum_{n=1}^{\infty}\sigma_1(n)q^n
    =\frac{P(q)-1}{24},
\end{align*}
equivalently
\begin{equation*}
    24\theta E(q)=E(q)(P(q)-1).
\end{equation*}
Since $E(q)$ has constant term $1$, every
$H(q)\in\Q_5[[q]]$ can be uniquely written as
\begin{equation*}
    H(q)=E(q)Y(q),\qquad
    Y(q)=\sum_{k=0}^{\infty}y_{k}q^{k}\in\Q_5[[q]].
\end{equation*}
By the product rule for $\theta$,
\begin{align*}
    \mathcal{L}H(q)
    &=(P(q)-24\theta)(E(q)Y(q))\\
    &=P(q)E(q)Y(q)-24(\theta E(q))Y(q)
      -24E(q)\theta Y(q)\\
    &=(P(q)E(q)-24\theta E(q))Y(q)
      -24E(q)\theta Y(q)\\
    &=E(q)(Y(q)-24\theta Y(q)).
\end{align*}
Thus $\mathcal{L}H(q)=1$ is equivalent to
\begin{equation*}
    Y(q)-24\theta Y(q)
    =E^{-1}(q)
    =\sum_{k=0}^{\infty}p(k)q^k.
\end{equation*}
Comparing coefficients gives
\begin{equation*}
    (1-24k)y_k=p(k)\qquad(k\ge0).
\end{equation*}
Since $1-24k\ne0$ for every integer $k\ge0$, each coefficient
$y_k$ is uniquely determined. Therefore the equation \eqref{LH=1formal} has a unique
formal solution in $\Q_5[[q]]$, namely
\begin{equation*}
    H(q)=E(q)\sum_{k=0}^{\infty}\frac{p(k)}{1-24k}q^k.
\end{equation*}

On the other hand, by \Cref{BS=g}, we have already proved that
$S(z)\in\Z_5[[z]]$ and $\mathcal{B}S(z)=g^-(z)$, where
$g^-(z)=C^{-5/4}(z)$ and $g^+(z)=C^{5/4}(z)$. Using
\eqref{LtoT} and \cref{TB}, we obtain
\begin{align*}
    \mathcal{L}\bigl(f_5(q)g^+(z(q))S(z(q))\bigr)
    &=\bigl(\mathcal{T}(g^+S)\bigr)(z(q))\\
    &=(g^+\mathcal{B}S)(z(q))\\
    &=(g^+g^-)(z(q))=1.
\end{align*}
The uniqueness of the formal solution of \eqref{LH=1formal} gives the following theorem.
\begin{theorem}\label{thm:fcs}
    We have the following identity.
  \begin{equation}\label{fCS}
    E(q)\sum_{k=0}^{\infty}\frac{p(k)}{1-24k}q^k= f_5(q)C^{5/4}(z(q))S(z(q)),
\end{equation}
where $S(z)$ is the solution defined in \Cref{BS=g}, $f_{5}(q)=R(q)/Q^{2}(q)$, $z(q)=\Delta(q)/Q^{3}(q)$ and
\begin{equation*}
   C(z(q))=\sum_{n=0}^{\infty}\frac{(6n)!}{(3n)!(n!)^3}\left(\frac{\Delta(q)}{Q^{3}(q)}\right)^n.
\end{equation*}
\end{theorem}

\cref{gpm} gives $g^+(z)\in\Z_5[[z]]$.
Since $Q(q),R(q)\in\Z[[q]]$ and $Q(0)=1$, we also have
$f_5(q)=R(q)/Q^{2}(q)\in\Z_5[[q]]$. Together with
$S(z)\in\Z_5[[z]]$ and $z(q)\in q\Z_5[[q]]$, this shows
that the right-hand side of \eqref{fCS}
belongs to $\Z_5[[q]]$. Since $E^{-1}(q)\in\Z_{5}[[q]]$, multiplying \eqref{fCS} by $E^{-1}(q)$ gives
\begin{equation}\label{pk1-24k}
    \frac{p(k)}{1-24k}\in\Z_{5},\quad\forall k\ge 0.
\end{equation}
For an integer $t\ge1$, let $\beta_5(t)$ be the unique integer satisfying
\[
 0\le\beta_{5}(t)<5^t\quad \text{and}
 \quad 24\beta_{5}(t)\equiv1\pmod{5^t}.
\]
For an integer $n\ge0$, taking $k=5^{t}n+\beta_{5}(t)$ in
\[
\frac{p(k)}{1-24k},
\]
we find that
\begin{equation*}
    v_{5}(1-24(5^{t}n+\beta_{5}(t)))\ge t,\quad\forall n\ge0,\quad\forall t\ge1.
\end{equation*}
By \eqref{pk1-24k}, we conclude that
\begin{equation*}
    p(5^{t}n+\beta_{5}(t))\equiv 0\pmod{5^{t}},
\end{equation*}
for every integer $n\ge0$ and every integer $t\ge1$. The identity \eqref{fCS} therefore gives a new proof of \eqref{eq:RC5}.

\subsection{Construction of polynomial solutions}
We now give an explicit construction of the polynomial solutions
in \cref{p5tn}. We first
approximate $K(z)$ by the logarithmic derivative of a finite truncation of $C(z)$.

\begin{lemma}\label{sec3:Dwork}
For every integer $s\ge0$, put
\begin{equation*}
    N_s=\lfloor(5^s-1)/6\rfloor,\qquad
    C_{N_s}(z)=\sum_{n=0}^{N_s}c_nz^n.
\end{equation*}
Then for every integer $s\ge1$,
\begin{equation}\label{sec3:Dwork-ratio}
    \frac{C(z)}{C(z^5)}
    \equiv\frac{C_{N_s}(z)}{C_{N_{s-1}}(z^5)}
    \pmod{5^s}.
\end{equation}
Moreover, for every integer $s\ge0$,
\begin{equation}\label{sec3:Dwork-log}
    K(z)-\frac{\delta C_{N_s}(z)}{C_{N_s}(z)}
    \in5^s\Z_5[[z]].
\end{equation}
\end{lemma}

\begin{proof}
Consider the Laurent polynomial
\begin{equation*}
    \Lambda=x_1+x_2+x_3+x_1^{-1}x_2^{-1}x_3^{-3}.
\end{equation*}
Its Newton polytope is the convex hull of
\begin{equation*}
    v_1=(1,0,0),\quad v_2=(0,1,0),\quad
    v_3=(0,0,1),\quad v_4=(-1,-1,-3).
\end{equation*}
The first three points affinely span the plane $u_1+u_2+u_3=1$,
while $v_4$ lies outside this plane. Thus their convex hull is a
tetrahedron. The origin is an interior point because
\begin{equation*}
    0=\frac16v_1+\frac16v_2+\frac12v_3+\frac16v_4.
\end{equation*}
Let $u=(u_1,u_2,u_3)$ be an interior lattice point and write
$u=\sum_{i=1}^{4}\lambda_iv_i$ with $\lambda_i>0$ and
$\sum_{i=1}^{4}\lambda_i=1$. Then
\begin{equation*}
    u_1=\lambda_1-\lambda_4,\qquad
    u_2=\lambda_2-\lambda_4,\qquad
    u_3=\lambda_3-3\lambda_4.
\end{equation*}
Since $u_1$ and $u_2$ are integers in $(-1,1)$, they both vanish.
Hence $\lambda_1=\lambda_2=\lambda_4$, and the sum $\sum\limits_{i=1}^{4}\lambda_i=1$ gives $3\lambda_4=1-\lambda_3$.
It follows that $u_3=2\lambda_3-1$. This is also an integer in
$(-1,1)$, so $u_3=0$. Thus the origin is the only interior lattice
point of the Newton polytope.

Let $\mu_m=\operatorname{CT}(\Lambda^m)$, where $\operatorname{CT}$
denotes the constant term in $x_1,x_2,x_3$. By the multinomial theorem,
\begin{align*}
    \Lambda^m
    &=(x_1+x_2+x_3+x_1^{-1}x_2^{-1}x_3^{-3})^m\\
    &=\sum_{\substack{a,b,c,d\ge0\\a+b+c+d=m}}
      \frac{m!}{a!b!c!d!}
      x_1^{a-d}x_2^{b-d}x_3^{c-3d}.
\end{align*}
A summand contributes to the constant term precisely when
$a-d=b-d=c-3d=0$. Thus $a=b=d=n$ and $c=3n$ for some $n\ge0$,
so $m=6n$. It follows that
\begin{equation*}
    \mu_m=
    \begin{cases}
        \displaystyle\frac{(6n)!}{(3n)!(n!)^3}=c_n,&m=6n,\\
        0,&6\nmid m.
    \end{cases}
\end{equation*}
Consequently,
\begin{align*}
    \Phi(v)&=\sum_{m=0}^{\infty}\mu_mv^m=C(v^6),\\
    \Phi_s(v)&=\sum_{m=0}^{5^s-1}\mu_mv^m
       =\sum_{n=0}^{N_s}c_nv^{6n}=C_{N_s}(v^6),
\end{align*}
since $6n\le5^s-1$ is equivalent to $n\le N_s$.
By \cite[Theorem~1.1]{MellitVlasenko2016},
\begin{equation*}
    \frac{\Phi(v)}{\Phi(v^5)}
    \equiv\frac{\Phi_s(v)}{\Phi_{s-1}(v^5)}
    \pmod{5^s}\qquad(s\ge1).
\end{equation*}
Substituting the expressions for $\Phi$ and $\Phi_s$ gives
\eqref{sec3:Dwork-ratio} with $z=v^6$. Since
$[v^{6n}]H(v^6)=[z^n]H(z)$ for every $H(z)\in\Z_5[[z]]$,
this proves the congruence \eqref{sec3:Dwork-ratio} in $\Z_{5}[[z]]$.

For units $U,V\in\Z_5[[z]]$ with $U\equiv V\pmod{5^s}$, we have
\begin{equation*}
    \frac{\delta U}{U}-\frac{\delta V}{V}
    =\frac{V\delta(U-V)-(U-V)\delta V}{UV}
    \in5^s\Z_5[[z]].
\end{equation*}
Put
\begin{equation*}
    K_s(z)=\frac{\delta C_{N_s}(z)}{C_{N_s}(z)},\qquad
    e_s(z)=K(z)-K_s(z).
\end{equation*}
By the chain rule,
\begin{equation*}
    \delta\bigl(F(z^5)\bigr)=5(\delta F)(z^5).
\end{equation*}
Thus the logarithmic derivatives of the two sides of
\eqref{sec3:Dwork-ratio} are
\begin{align*}
    \frac{\delta\bigl(C(z)/C(z^5)\bigr)}{C(z)/C(z^5)}
    &=\frac{\delta C(z)}{C(z)}
      -\frac{\delta\bigl(C(z^5)\bigr)}{C(z^5)}\\
    &=K(z)-5K(z^5)
\end{align*}
and
\begin{align*}
    \frac{\delta\bigl(C_{N_s}(z)/C_{N_{s-1}}(z^5)\bigr)}
         {C_{N_s}(z)/C_{N_{s-1}}(z^5)}
    &=\frac{\delta C_{N_s}(z)}{C_{N_s}(z)}
      -\frac{\delta\bigl(C_{N_{s-1}}(z^5)\bigr)}{C_{N_{s-1}}(z^5)}\\
    &=K_s(z)-5K_{s-1}(z^5).
\end{align*}
Then
\begin{equation*}
    K(z)-5K(z^5)\equiv K_s(z)-5K_{s-1}(z^5)\pmod{5^s}.
\end{equation*}
Rearranging yields
\begin{equation}\label{esz}
    e_s(z)\equiv5e_{s-1}(z^5)\pmod{5^s}\qquad(s\ge1).
\end{equation}

Since $C_{N_0}(z)=1$, we have $K_0=0$. Also,
$C(z)\in1+z\Z_5[[z]]$, so $e_0(z)=K(z)=\delta C(z)/C(z)\in\Z_5[[z]]$.
Suppose that $e_{s-1}(z)\in5^{s-1}\Z_5[[z]]$ for some $s\ge1$.
Substituting $z^5$ for $z$ preserves divisibility of the coefficients
by $5^{s-1}$, so $5e_{s-1}(z^5)\in5^s\Z_5[[z]]$.
The congruence \eqref{esz} therefore gives $e_s\in5^s\Z_5[[z]]$.
This proves \eqref{sec3:Dwork-log} by induction.
\end{proof}

\begin{theorem}\label{sec3:finite-construction}
For every integer $j\ge1$, there exists a polynomial
$A_{5,j}(z)\in\Z_5[z]$ such that
\begin{equation*}
    \mathcal{T}A_{5,j}(z)\equiv1\pmod{5^j}.
\end{equation*}
Consequently,
\begin{equation*}
    H_{5,j}(q)=f_5(q)A_{5,j}(z(q))
    \in\mathcal{M}_{-2}(\Z_5)
\end{equation*}
satisfies $\mathcal{L}H_{5,j}(q)\equiv1\pmod{5^j}$.
\end{theorem}

\begin{proof}
Fix an integer $j\ge1$, and put
\begin{equation*}
    N=N_{j-1}=\lfloor(5^{j-1}-1)/6\rfloor,\qquad
    D_j=(j-1)N.
\end{equation*}
By \cref{cn} and $\kappa(n)\ge1$ for $n\ge1$,
\begin{equation*}
    C_N(z)-1\in5z\Z_5[z].
\end{equation*}
Define the polynomials
\begin{align*}
    U_j(z)&=\sum_{h=0}^{j-1}\binom{5/4}{h}(C_N(z)-1)^h,\\
    V_j(z)&=\sum_{h=0}^{j-1}\binom{-5/4}{h}(C_N(z)-1)^h.
\end{align*}
Since $\pm5/4\in\Z_5$, their binomial coefficients belong
to $\Z_5$. For $h\ge j$, we have $(C_N(z)-1)^h\in5^j\Z_5[z]$. Therefore
\begin{equation}\label{sec3:binomial-truncations}
    U_j\equiv g_N^+,\qquad V_j\equiv g_N^-
    \pmod{5^j},\qquad
    \deg U_j,\deg V_j\le D_j.
\end{equation}
In particular,
\begin{equation*}
    g_{N,n}^-\in5^j\Z_5\qquad(n>D_j).
\end{equation*}

By \cref{BS=g}, the unique formal solution of $\mathcal{B}S_N(z)=g_N^-(z)$ is
\begin{equation*}
    S_N(z)=\sum_{n=0}^{\infty}s_{N,n}z^n,
\end{equation*}
which belongs to $\Z_5[[z]]$. Choose the unique integer $\nu_j$
satisfying
\begin{equation*}
    D_j\le\nu_j<D_j+5^j,\qquad
    24\nu_j+11\equiv0\pmod{5^j}.
\end{equation*}
Such an integer exists because $24$ is invertible modulo
$5^j$. Put
\begin{equation*}
    S_{5,j}(z)=\sum_{n=0}^{\nu_j}s_{N,n}z^n\in\Z_5[z].
\end{equation*}
Applying \eqref{Bzn} term by term to
$S_{5,j}(z)=\sum_{n=0}^{\nu_j}s_{N,n}z^n$, we obtain
\begin{align*}
    \mathcal{B}S_{5,j}(z)
    &=\sum_{n=0}^{\nu_j}(1-24n)s_{N,n}z^n
      +1728\sum_{n=0}^{\nu_j}(24n+11)s_{N,n}z^{n+1}\\
    &=\sum_{n=0}^{\nu_j}(1-24n)s_{N,n}z^n
      +1728\sum_{n=1}^{\nu_j+1}(24n-13)s_{N,n-1}z^n\\
    &=s_{N,0}+\sum_{n=1}^{\nu_j}
      \bigl((1-24n)s_{N,n}+1728(24n-13)s_{N,n-1}\bigr)z^n\\
    &\quad+1728(24\nu_j+11)s_{N,\nu_j}z^{\nu_j+1}.
\end{align*}
On the other hand, comparing coefficients in
$\mathcal{B}S_N(z)=g_N^-(z)$ gives $s_{N,0}=1$ and
\begin{equation*}
    (1-24n)s_{N,n}+1728(24n-13)s_{N,n-1}=g_{N,n}^-
    \qquad(n\ge1).
\end{equation*}
Hence
\begin{equation*}
    \mathcal{B}S_{5,j}(z)
    =1+\sum_{n=1}^{\nu_j}g_{N,n}^-z^n
      +1728(24\nu_j+11)s_{N,\nu_j}z^{\nu_j+1}.
\end{equation*}
Subtracting $g_N^-(z)=1+\sum_{n=1}^{\infty}g_{N,n}^-z^n$ yields
\begin{equation}\label{BS5j}
    \mathcal{B}S_{5,j}(z)-g_N^-(z)
=1728(24\nu_j+11)s_{N,\nu_j}z^{\nu_j+1}-\sum_{n=\nu_j+1}^{\infty}g_{N,n}^-z^n.
\end{equation}
The first term on the right-hand side of \eqref{BS5j} is divisible by $5^j$ by the choice of
$\nu_j$. Every coefficient in the series
\begin{equation*}
    \sum_{n=\nu_j+1}^{\infty}g_{N,n}^-z^n
\end{equation*}
is divisible by
$5^j$ because $n>\nu_j\ge D_j$. Thus
\begin{equation}\label{sec3:truncated-B-solution}
    \mathcal{B}S_{5,j}(z)\equiv g_N^-(z)\pmod{5^j}.
\end{equation}

We now pass from $\mathcal{B}$ to $\mathcal{T}$.
By \eqref{sec3:Dwork-log} with $s=j-1$,
\begin{equation*}
    K(z)-\frac{\delta C_N(z)}{C_N(z)}
    \in5^{j-1}\Z_5[[z]].
\end{equation*}
This also holds when $j=1$, since $C_{N_0}=1$ and
$K\in\Z_5[[z]]$. Since $v_5(30)=1$,
\begin{equation}\label{sec3:gauge-error}
    30D(z)\left(K(z)-\frac{\delta C_N(z)}{C_N(z)}\right)
    \in5^j\Z_5[[z]].
\end{equation}
Recall that $\mathcal{T}=\mathcal{B}+30DK$ and
$g_N^+=C_N^{5/4}$. The formal chain rule gives
\begin{equation*}
    \delta g_N^+(z)
    =\frac54g_N^+(z)\frac{\delta C_N(z)}{C_N(z)}.
\end{equation*}
The product rule, \eqref{sec3:gauge-error}, and
\eqref{sec3:truncated-B-solution} give
\begin{align*}
    \mathcal{T}(g_N^+S_{5,j})
    &=g_N^+\mathcal{B}S_{5,j}
      +30DKg_N^+S_{5,j}
      -24D(\delta g_N^+)S_{5,j}\\
    &=g_N^+\mathcal{B}S_{5,j}
      +30Dg_N^+\left(K-\frac{\delta C_N}{C_N}\right)S_{5,j}\\
    &\equiv g_N^+\mathcal{B}S_{5,j}
    \equiv g_N^+g_N^-=1\pmod{5^j}.
\end{align*}

Finally, put
\begin{equation}\label{sec3:polynomial-construction}
    A_{5,j}(z)=U_j(z)S_{5,j}(z)\in\Z_5[z].
\end{equation}
By \eqref{sec3:binomial-truncations},
$A_{5,j}(z)\equiv g_N^{+}(z)S_{5,j}(z)\pmod{5^j}$. We have
\begin{equation*}
    \mathcal{T}A_{5,j}
    \equiv\mathcal{T}(g_N^+S_{5,j})
    \equiv1\pmod{5^j}.
\end{equation*}
By \cref{propsec2:coordinates},
$H_{5,j}(q)=f_5(q)A_{5,j}(z(q))$ belongs to
$\mathcal{M}_{-2}(\Z_5)$. Substitution $z=z(q)$ preserves
coefficientwise congruences, so \eqref{LtoT} gives
\begin{equation*}
    \mathcal{L}H_{5,j}(q)
    =(\mathcal{T}A_{5,j})(z(q))
    \equiv1\pmod{5^j}.
\end{equation*}
Since $j\ge1$ was arbitrary, this completes the construction
required in \eqref{sec3:5equation}. 
\end{proof}
By \Cref{p5tn}, the polynomial solutions constructed in \Cref{sec3:finite-construction} yield \eqref{eq:RC5}.

%% file: sections/section5_sharpness.tex
\section{The exact power of \texorpdfstring{$5$}{5}}
\label{sec:sharpness}

The partition identity \eqref{fCS} also shows that the exponent $t$
in \eqref{eq:RC5} is best possible.

\begin{theorem}\label{thm:sharpness5}
For every integer $t\ge1$, we have
\[
    \min_{n\ge0}v_5\bigl(p(5^tn+\beta_5(t))\bigr)
    =v_5\bigl(p(\beta_5(t))\bigr)=t.
\]
\end{theorem}

\begin{proof}
Put $N=\beta_5(t)$. Since $N<5^t$, its base-$5$ expansion has at
most $t$ nonzero digits. By \Cref{BS=15adicvaluation} and
\eqref{1-24nbn},
\[
    t\le v_5(1-24N)\le v_5\bigl((1-24N)b_N\bigr)
    \le\kappa(N)\le t.
\]
Thus $v_5(1-24N)=t$ and $b_N$ is a $5$-adic unit. Let
\[
S(z)=\sum_{n=0}^{\infty}s_nz^n\in\Z_5[[z]]
\]
be the unique solution
from \Cref{BS=g}. By \Cref{gpm} and \eqref{1-24nbn}, the right-hand
side of \eqref{sbsb} belongs to $5\Z_5$ for every $n\ge1$. Since
$s_0=b_0=1$, summing \eqref{sbsb} gives $s_N/b_N\in1+5\Z_5$, and
hence $s_N\equiv b_N\pmod5$.

We now extract the coefficient of $q^N$ in
\[
    Y(q)=\sum_{k=0}^{\infty}\frac{p(k)}{1-24k}q^k
    =\frac{R(q)}{E(q)Q^2(q)}C^{5/4}(z(q))S(z(q)),
\]
where the last equality follows from \eqref{fCS}. As in
\Cref{p5:section}, we have
\[
    z(q)=q\frac{E^{24}(q)}{Q^3(q)},\qquad
    \frac{dz}{z}=\frac{R(q)}{Q(q)}\frac{dq}{q}.
\]
Using the inverse substitution \eqref{qz} in the formal residue gives
\begin{align*}
    \frac{p(N)}{1-24N}
    &=\operatorname*{Res}_{q=0}q^{-N}Y(q)\frac{dq}{q}\\
    &=[z^N]\frac{E^{24N-1}(q(z))}{Q^{3N+1}(q(z))}
        C^{5/4}(z)S(z).
\end{align*}
To justify the change of variable, observe that $z^m\,dz/z$
has residue zero in $q$ for every nonzero integer $m$, since it
equals $d(z^m)/m$. For $m=0$ the residue is $1$ since $z(q)=q+O(q^2)$.

Since $5^t\mid24N-1$ and $E(q(z))\in1+z\Z_5[[z]]$, the
Frobenius map modulo $5$ gives
\[
    E^{24N-1}(q(z))\equiv1\pmod{(5,z^{5^t})}.
\]
Also, $Q(q(z))\equiv1\pmod5$ and $C^{5/4}(z)\equiv1\pmod5$
by the expansion of $Q(q)$ and \Cref{gpm}, respectively.
Since $S(z)=\sum_{n=0}^{\infty}s_nz^n\in\Z_5[[z]]$ and $N<5^t$,
extracting the coefficient of $z^N$ gives $[z^N]S(z)=s_N$, and
combining this with $s_N\equiv b_N\pmod5$ yields
\begin{equation}\label{eq:sharpness-coefficient}
    \frac{p(N)}{1-24N}\equiv s_N\equiv b_N\pmod5.
\end{equation}
Thus $v_5(p(N))=t$ since $b_N$ is a $5$-adic unit, and combining this with \eqref{eq:RC5} completes the proof.
\end{proof}

The residue of $b_N$ in \eqref{eq:sharpness-coefficient} gives a
refinement of \Cref{thm:sharpness5}.

\begin{proposition}\label{prop:sharpness-unit5}
For every integer $t\ge1$, we have
\[
    \frac{p(\beta_5(t))}{5^t}\equiv3^{t-1}\pmod5.
\]
\end{proposition}

Watson \cite[p.~111]{Watson1938Partitions} proved this congruence
separately for even and odd $t$. F.~G.~Garvan
\cite[Lemma~2.2.7, pp.~34--35]{Garvan1982} gave another proof
using the recurrences of Hirschhorn and Hunt \cite{HirschhornHunt1981}.

\begin{proof}
Let $N=\beta_5(t)$. As in the proof of \Cref{BS=15adicvaluation}, write
\[
    \rho_j=\frac{\xi_j5^j+13}{24},\qquad
    \eta_j=\frac{\zeta_j5^j+1}{24},\qquad
    (\xi_j,\zeta_j)=
    \begin{cases}
        (7,19),&j\text{ odd},\\
        (11,23),&j\text{ even}.
    \end{cases}
\]
Thus $\rho_0=\eta_0=1$ and $\eta_t=N$. Since $24N\equiv24\eta_j
\equiv1\pmod{5^j}$ for $0\le j\le t$, we may put
$N_j=(N-\eta_j)/5^j\in\Z$. Then $N_0=N-1$, $N_t=0$ and
for $0\le j<t$,
\begin{equation}\label{eq:sharpness-digits}
    N_j-5N_{j+1}=\frac{5\zeta_{j+1}-\zeta_j}{24}
    =\begin{cases}
        3,&j\text{ even},\\
        4,&j\text{ odd}.
    \end{cases}
\end{equation}

Recall that 
\[
b_N=1728^N\prod_{r=1}^N\frac{24r-13}{24r-1}.
\]
For $1\le j\le t$, we have $5^{j-1}<\rho_j<\eta_j<5^j$. Hence
$0<\eta_j-\rho_j<5^j$, and $N-\rho_j=5^jN_j+(\eta_j-\rho_j)$ gives
$\lfloor(N-\rho_j)/5^j\rfloor=N_j$. Therefore the indices $1\le r\le N$
with $5^j\mid(24r-13)$ and $5^j\mid(24r-1)$ are $r=\rho_j+5^jh$ and
$r=\eta_j+5^jh$, respectively, with $0\le h\le N_j$ in both cases.
This description also holds for $j=0$ (as $\rho_0=\eta_0=1$ and
$N_0=N-1$), while no factor is divisible by $5^{t+1}$ since
$\eta_{t+1}>\rho_{t+1}>5^t>N$. In particular, for each $1\le j\le t$,
the numerator and denominator have the same number $N_j+1$ of factors
divisible by $5^j$, so all powers of $5$ cancel.

Grouping the factors by their exact $5$-adic valuation
$j\in\{0,\dots,t\}$ and cancelling $5^j$, we observe that
\[
    \frac{24(\rho_j+5^jh)-13}{5^j}=24h+\xi_j,\qquad
    \frac{24(\eta_j+5^jh)-1}{5^j}=24h+\zeta_j.
\]
Such a factor has exact valuation $j$ precisely when this quotient is
not divisible by $5$. Thus $b_N=1728^N\prod_{j=0}^t u_j$, where
\[
    u_j:=
    \frac{\displaystyle\prod_{\substack{0\le h\le N_j\\5\nmid(24h+\xi_j)}}(24h+\xi_j)}
         {\displaystyle\prod_{\substack{0\le h\le N_j\\5\nmid(24h+\zeta_j)}}(24h+\zeta_j)}.
\]

We have $24h+\xi_j\equiv\xi_j-h\pmod{5}$ and
$24h+\zeta_j\equiv\zeta_j-h\pmod{5}$. As $h$ runs over any block of five
consecutive integers, both expressions run over all residue classes
modulo $5$, so the nonzero residues in each product multiply to
$1\cdot2\cdot3\cdot4\equiv-1\pmod5$ and their quotient is $1\pmod5$.
The range $0\le h\le N_j$ contains $N_j+1$ integers. Using
\eqref{eq:sharpness-digits}, we evaluate $u_j\pmod5$ in three cases:
\begin{itemize}
    \item If $j<t$ is odd, then $N_j+1=5(N_{j+1}+1)$ splits into
    complete blocks of five, so $u_j\equiv1\pmod5$.
    \item If $j<t$ is even, then $N_j+1=5N_{j+1}+4$. Removing
    $N_{j+1}$ complete blocks of five leaves four values
    $h\equiv0,1,2,3\pmod5$. Since
    $(\xi_j,\zeta_j)=(11,23)\equiv(1,3)\pmod5$, the values of
    $\xi_j-h$ are $1,0,-1,-2$ and those of $\zeta_j-h$ are $3,2,1,0$
    modulo $5$. Omitting zeros gives
    \[
        u_j\equiv\frac{1\cdot(-1)\cdot(-2)}{3\cdot2\cdot1}\equiv2\pmod5.
    \]
    \item If $j=t$, then $N_t=0$, so only $h=0$ occurs and
    $u_t=\xi_t/\zeta_t$.
\end{itemize}

There are $e=\lceil t/2\rceil$ even integers $j$ with $0\le j<t$.
Since $1728\equiv3\pmod5$ and $1-24N=-\zeta_t5^t$, it follows from
\eqref{eq:sharpness-coefficient} that
\[
    \frac{p(N)}{5^t}\equiv-\zeta_t b_N
    \equiv-\zeta_t3^N2^e\,\frac{\xi_t}{\zeta_t}
    =-\xi_t3^N2^e\pmod5.
\]
Reducing \eqref{eq:sharpness-digits} modulo $4$ gives $N_j-N_{j+1}\equiv3\pmod4$ for even $j<t$ and
$N_j-N_{j+1}\equiv0\pmod4$ for odd $j<t$. Summing over $0\le j<t$
yields $N-1=N_0-N_t\equiv3e\equiv-e\pmod4$, so $N\equiv1-e\pmod4$.
Since $3^4\equiv1\pmod5$ and $3^{-1}\equiv2\pmod5$, we have
$3^N2^e\equiv3^{1-e}2^e\equiv3\cdot4^e\pmod5$, and therefore
\[
    \frac{p(N)}{5^t}\equiv-3\xi_t4^e
    \equiv\begin{cases}
        4^m,&t=2m+1,\\
        3\cdot4^m,&t=2m+2
    \end{cases}
    \pmod5,
\]
where we used $e=m+1$ in both cases together with
$\xi_t=7\equiv2\pmod5$ for odd $t$ and $\xi_t=11\equiv1\pmod5$ for
even $t$. Since $3^2\equiv4\pmod5$, both residues are congruent to $3^{t-1}$ modulo $5$.
\end{proof}

%% file: sections/section6_summary.tex
\section{Summary}\label{sec:summary}
We summarize what we have done in this article. First, in
\Cref{sec:coefficient-extraction}, we expressed Ramanujan's partition
congruences \eqref{eq:RC5} as equivalent $U_5$-divisibility conditions
\[
U_5^s\Delta^{r_{5,k}}\in 5^s\Z_5[[q]] \quad (1\le s\le k).
\]
 Next, in \Cref{sec2:serre},
using the relation $U_5\theta=5\theta U_5$ in \eqref{eq:Utheta}
together with Serre's theory of $\ell$-adic modular forms, we
transferred these $U_5$-divisibility conditions to the existence of a $\theta$-preimage $G_{5,k}$ such that 
\[
\theta G_{5,k}\equiv\Delta^{r_{5,k}}\pmod{5^k}
\]
in $\mathcal{M}_{12r_{5,k}-2}(\Z_5)$ (\Cref{thm:511M}), and then
divided by $\Delta^{r_{5,k}}$ (\Cref{sec2:Delta-division,sec2:scalar-L})
to reduce this congruence to the differential congruence
\[
 \mathcal{L}H_{5,j}\equiv 1\pmod{5^j}
\]
in $\mathcal{M}_{-2}(\Z_5)$ for every $j\ge1$, where
$\mathcal{L}=P-24\theta$ (\Cref{L511}). Identifying
$\mathcal{M}_{-2}(\Z_5)=f_5\Z_5\langle z\rangle$
(\Cref{propsec2:coordinates}) then allowed us to seek polynomial
representatives $f_5(q)A_{5,j}(z(q))$ modulo each power of $5$
(\Cref{p5tn}).

In \Cref{p5:section}, passing from $q$ to $z$ by the inverse
substitution $q=q(z)$ transformed $\mathcal{L}$ (acting on
$f_5(q)A(z(q))$) into a first-order differential operator $\mathcal{T}$
acting on formal power series $A(z)$. Because $\mathcal{T}$ involves
the formal power series $W(z)=P(q(z))f_5(q(z))$, it is difficult to
handle directly. Using the hypergeometric identity $C^2(z(q))=Q(q)$
(\Cref{lem:Q-hypergeometric}), we eliminated $W(z)$ and decomposed
$\mathcal{T}$ as
\[
 \mathcal{T}A(z)=\bigl(\mathcal{B}+30\,D(z)K(z)\bigr)A(z),
\]
where $\mathcal{B}$ is a first-order differential operator with
polynomial coefficients, $D(z)=1-1728z$, and $K(z)=\delta C(z)/C(z)$
with $\delta=z\,d/dz$. Conjugating by $C^{5/4}(z)$ cancelled
$30\,D(z)K(z)$ and reduced $\mathcal{T}(C^{5/4}S)=1$ to
$\mathcal{B}S=C^{-5/4}$ (\Cref{TB}), whose unique $5$-integral solution
(\Cref{BS=g}) yielded the exact formal solution \eqref{fCS} of
$\mathcal{L}H=1$ (\Cref{thm:fcs}) and a proof of \eqref{eq:RC5}.

However, this formal solution does not lie in $\mathcal{M}_{-2}(\Z_5)$,
since the coefficients of $C^{5/4}(z)S(z)$ do not tend $5$-adically to
$0$. To obtain the polynomial solutions $A_{5,j}(z)\in\Z_5[z]$ modulo
$5^j$ sought by our framework, which give elements
$f_5(q)A_{5,j}(z(q))\in\mathcal{M}_{-2}(\Z_5)$, we approximated $K(z)$
modulo $5^{j-1}$ by the logarithmic derivative of a finite truncation
$C_N(z)$ of $C(z)$ using Dwork congruences (\Cref{sec3:Dwork}). Because
$v_5(30)=1$, conjugating by $C_N^{5/4}(z)$ cancelled the term
$30\,D(z)K(z)$ modulo $5^j$ and yielded explicit polynomial solutions
to $\mathcal{L}H_{5,j}\equiv 1\pmod{5^j}$ for every $j\ge1$
(\Cref{sec3:finite-construction}), completing the proof of
\eqref{eq:RC5} through \Cref{p5tn}. Finally, in \Cref{sec:sharpness},
we used \eqref{fCS} to prove that the exponent $t$ in \eqref{eq:RC5} is
best possible (\Cref{thm:sharpness5}) and to determine the residue of
$p(\beta_5(t))/5^t$ modulo $5$ (\Cref{prop:sharpness-unit5}).